\documentclass[11pt,a4paper]{amsart}
\usepackage[margin=1.15in]{geometry}
\usepackage{amsmath,amssymb,amsthm}
\usepackage{enumitem}

\newcommand{\Q}{\mathbb{Q}}
\newcommand{\Z}{\mathbb{Z}}
\newcommand{\R}{\mathbb{R}}
\newcommand{\C}{\mathbb{C}}
\newcommand{\F}{\mathbb{F}}
\newcommand{\OO}{\mathcal{O}}
\newcommand{\cF}{\mathcal{F}}
\newcommand{\cG}{\mathcal{G}}
\newcommand{\Sel}{\operatorname{Sel}}
\newcommand{\m}{\mathfrak{m}}
\newcommand{\Gal}{\operatorname{Gal}}
\newcommand{\Tr}{\operatorname{Tr}}
\newcommand{\Hom}{\operatorname{Hom}}
\newcommand{\rank}{\operatorname{rank}}
\newcommand{\Ut}{\widetilde U}
\newcommand{\Fr}{\mathrm{Fr}}
\newcommand{\Hh}{\widehat H}

\theoremstyle{plain}
\newtheorem{theorem}{Theorem}[section]
\newtheorem{proposition}[theorem]{Proposition}
\newtheorem{lemma}[theorem]{Lemma}
\newtheorem{corollary}[theorem]{Corollary}
\newtheorem{conjecture}[theorem]{Conjecture}
\theoremstyle{definition}
\newtheorem{remark}[theorem]{Remark}

\begin{document}

\title{Rubin's conjecture at the prime 2}
\author{Ashay Burungale}
\address{Department of Mathematics, The University of Texas at Austin, Austin, TX 78712, USA}
\email{ashayk@utexas.edu}

\author{Yukako Kezuka}
\address{Graduate School of Mathematical Sciences, The University of Tokyo, 3-8-1 Komaba, Meguro-ku, Tokyo 153-8914, Japan}
\email{kezuka@ms.u-tokyo.ac.jp}
\date{}

\begin{abstract}
Rubin's conjecture, originally formulated for $p\geq5$, describes the module of norm-compatible local units in the anticyclotomic $\mathbb{Z}_p$-extension of the unramified quadratic extension of $\mathbb{Q}_p$ as the direct sum of two submodules cut out by the parity of conductor exponents. It was proved for $p\geq5$ by Burungale, Kobayashi and Ota, and for $p=3$ by Yan and Zhu. We formulate its $2$-adic analogue and prove that the same signed decomposition holds integrally at $p=2$. This case is not a formal specialisation of the odd-prime setting. The torsion subgroup $\mu_6$ of the Galois group of the Lubin--Tate tower has even order, so the eigenspace arguments available at odd primes break down. We establish integral freeness of the relevant local unit modules and prove the decomposition using an explicit elliptic unit and an explicit Heegner point on an elliptic curve of conductor $27$. As applications, every central $L$-value of a twist of this curve by a character of the anticyclotomic $\mathbb{Z}_2$-extension of $\mathbb{Q}(\sqrt{-3})$ with root number $+1$ is nonzero, and the corresponding minus signed Selmer group vanishes.
\end{abstract}



\maketitle

\section{Introduction}

In his foundational work \cite{Ru}, Rubin investigated the relationship between local units, elliptic units, and the arithmetic of elliptic curves with complex multiplication by an imaginary quadratic field $K$. When $p$ is inert in $K$, the completion of $K$ at $p$ is the unramified quadratic extension $\Phi$ of $\Q_p$, and over the two-variable Iwasawa algebra the modules of local and elliptic units have ranks $2$ and $1$, respectively, so that their quotient is not torsion.

Rubin addresses this by restricting the local units to the anticyclotomic $\Z_p$-extension of $\Phi$. There he defines two submodules $V^+_\infty$ and $V^-_\infty$ of the module $V_\infty$ of local units, by the vanishing of Coates--Wiles logarithmic derivatives at characters of odd and even conductor exponent, respectively. He shows that the elliptic units lie in one of them according to the sign of the functional equation, and conjectures \cite[Conj.~2.2]{Ru} that
\[
V_\infty=V^+_\infty\oplus V^-_\infty.
\]

Rubin formulated this conjecture for $p\geq5$ and reduced it to two global conditions \cite[Thm.~8.4]{Ru}: that the normalised central value of a suitable elliptic curve with complex multiplication be a $p$-adic unit, and that a Heegner point of such a curve over an auxiliary imaginary quadratic field be locally indivisible by $p$. Burungale, Kobayashi and Ota \cite{BKO} proved the conjecture for $p\geq5$ by another route, constructing an element of the plus part with unit derivative from Finis's theorem on the $p$-indivisibility of anticyclotomic $L$-values \cite{Fin}, and an optimal system of local points for the minus part from formal CM points.

The prime $3$ can still be treated within essentially the same local framework. Yan and Zhu \cite{YZ} proved the conjecture for $p=3$ by extending the approach of Burungale--Kobayashi--Ota, the main additional difficulty being the construction of formal CM points in characteristic $3$, owing to the extra automorphisms of the supersingular elliptic curve.

The situation at $p=2$ is fundamentally different. New difficulties arise already on the local side. The torsion subgroup $\mu_6$ of the local Lubin--Tate Galois group has order divisible by $2$, so the usual character idempotents for its order-two factor are no longer integral. Similarly, the usual Frobenius projectors used to separate the cyclotomic and anticyclotomic directions are no longer integral on the ring of integers of $\Phi$. On the global side, the $p$-indivisibility result
of Finis is also unavailable at $p=2$. Thus even the integral formulation of Rubin's conjecture at $p=2$ requires care, and it is not a priori clear that the signed direct-sum decomposition should persist without modification. One of the main findings of this paper is that, despite these difficulties, Rubin's conjecture admits a natural integral analogue at $p=2$ and that the signed decomposition holds in precisely the same form as for odd primes.

Following \cite{BKO}, we use the Lubin--Tate twist to define the corresponding module $V^*_\infty$ and its signed submodules $V^{*,\pm}_\infty$ at $p=2$. The signed submodules are again defined by the parity of conductor exponents (Conjecture~\ref{conj}).

\begin{theorem}
The $2$-adic analogue of Rubin's conjecture holds:
\[
V_\infty^*=V_\infty^{*,+}\oplus V_\infty^{*,-}.
\]
Both summands are free of rank one over the anticyclotomic Iwasawa algebra, and the plus part is generated by an elliptic unit.
\end{theorem}

We first establish the integral local framework at $p=2$. By separating the tame character of order $3$ from the wild involution $-1$ and proving the vanishing of the relevant Tate cohomology groups, we obtain the freeness of the twisted local unit modules and recover the equivalence of the invariant and coinvariant descriptions via the norm map (Remark~\ref{rem:inv}). We also show that, once the torsion is removed, the integral logarithm lattice splits into its Frobenius eigenspaces despite the non-integrality of the usual projectors (Lemma~\ref{lem:split}). A further difference from the odd-prime setting is that an anticyclotomic character of exact order $2^n\geq2$ has conductor exponent $n+2$, rather than $n+1$ as in the case of odd primes. The definition of the signed modules by conductor parity accounts for this shift and is compatible with the root numbers and the trace relations of the Heegner system.

We then establish a $2$-adic analogue of Rubin's criterion and verify its two conditions for the curve
\[
E\colon y^2+y=x^3-7
\]
of conductor $27$, a model of the Fermat cubic $x^3+y^3=1$, which has complex multiplication by $\Q(\sqrt{-3})$ and supersingular reduction at $2$. The two global constructions for this curve enter the proof in different ways. For the plus part, the normalised central value $L(E,1)/\Omega_E=1/3$ is a $2$-adic unit. In place of the input from Finis's theorem, we construct an explicit elliptic unit $\xi_\eta$. Its Coates--Wiles derivative $\delta(\xi_\eta)$ is a $2$-adic unit (Proposition~\ref{prop:exact}), and an exact interpolation formula, obtained from Eisenstein--Kronecker series, places $\xi_\eta$ in the plus part (Corollary~\ref{cor:plus}).

For the complementary direction we use Heegner points over $\Q(\sqrt{-11})$, the only imaginary quadratic field of class number one in which $3$ splits and $2$ is inert. With the choice of embedding in Theorem~\ref{thm:index}, the bottom Heegner point is
\[
Y=\Bigl(\frac{1-\sqrt{-11}}{2},\,-1-\sqrt{-11}\Bigr).
\]
It is not divisible by $2$ locally. The trace relations of the Heegner system then give the bound required by the Herbrand quotient computation in \S\ref{sec:criterion}.

The two inputs combine through the local criterion of Proposition~\ref{prop:crit}: at the bottom of the tower, the logarithm of a generator of the formal group and the Coates--Wiles derivative of $\xi_\eta$ at the trivial character have valuations $1$ and $-1$, so their product is a unit, which is the condition needed for the direct sum over the integral Iwasawa algebra.

Since the conjecture concerns only $\Phi$, the global objects are auxiliary: the six imaginary quadratic fields of class number one in which $2$ is inert all have completion $\Phi$ at $2$, and one curve serves for all of them.

As applications of the signed decomposition, we obtain arithmetic results for $E$ over the anticyclotomic $\Z_2$-extension of $\Q(\sqrt{-3})$ (see \S\ref{sec:app}). Let $\phi$ be the Hecke character associated with $E$. The central value $L(\phi\chi,1)$, for an anticyclotomic character $\chi$ of exact order $2^n$, is nonzero for every even $n$, and vanishes by the functional equation for every odd $n$. Correspondingly, the minus signed Selmer group vanishes, and the rank of $E$ can grow only at the odd layers of the tower, by at most the amount predicted by the conjecture of Birch and Swinnerton-Dyer.

The proof of Rubin's conjecture for $p\geq5$ opened the way to further developments in anticyclotomic Iwasawa theory at inert primes, including special value formulae for Rubin's $p$-adic $L$-function and the vanishing of its $\mu$-invariant \cite{BKO2,BHKO}, results on Tate--Shafarevich groups and anticyclotomic Hecke $L$-values \cite{BKO3,BKO4}, and the proof of Kato's epsilon conjecture for anticyclotomic CM deformations \cite{BKOY}. In a broader direction, Burungale, Kobayashi, Nakamura and Ota \cite{BKNO} have placed Rubin's conjecture in the framework of local sign decompositions for symplectic self-dual Galois representations of rank two. This framework has also led to the development of anticyclotomic Iwasawa theory at ramified primes \cite{BKNO2}. The present paper provides a starting point for investigating analogous questions at $p=2$.

\subsection*{Acknowledgements}
The authors thank Shinichi Kobayashi and Kentaro Nakamura for helpful discussions. The first author was partially supported by NSF grant DMS-2302064. The second author was supported by JSPS KAKENHI Grant Number JP25K17227.

\section{The local set-up}\label{sec:local}

Let $\Phi=\Q_2(\zeta_3)$ be the unramified quadratic extension of $\Q_2$, with ring of integers $\OO$, residue field $\F_4$ and nontrivial automorphism $\Fr$. Let $\mathrm{ord}$ be the valuation with $\mathrm{ord}(2)=1$, and put $\sqrt{-3}=1+2\zeta_3$, so that $\Fr(\sqrt{-3})=-\sqrt{-3}$. Fix a Lubin--Tate formal group $\cF$ over $\OO$ for the uniformiser $\varpi=-2$, so that $[\varpi]_\cF(X)\equiv X^4\pmod\varpi$; in \S\ref{sec:curve} it will be the formal group of an elliptic curve.

 Its logarithm $\lambda(X)=\sum_{j\ge1}a_jX^j$, normalised by $a_1=1$, satisfies $\mathrm{ord}(a_j)\ge-\lfloor\log_4j\rfloor$, because $\cF$ is strictly isomorphic over $\OO$ to the group with logarithm $\sum_kX^{4^k}/\varpi^k$; in particular $\lambda'(X)\in\OO[[X]]^\times$. Hence $\mathrm{ord}(\lambda(y))=\mathrm{ord}(y)$ whenever $\mathrm{ord}(y)>1/3$. The logarithm is injective on $\cF(\m_\Phi)$, since its kernel is the torsion and a nonzero point of $\cF[\varpi]$ generates an extension of $\Phi$ of degree $3$. Its image is a compact $\OO$-submodule of $2\OO$ containing elements of valuation $1$, so $\lambda\colon\cF(\m_\Phi)\xrightarrow{\sim}2\OO$; in particular $\cF(\m_\Phi)$ is free of rank one over $\OO$, and $[\varpi]_\cF\cF(\m_\Phi)=\cF(\m_\Phi^2)$.

For $n\ge0$ put $\Phi_n=\Phi(\cF[\varpi^{n+2}])$ and $\Phi_\infty=\bigcup_n\Phi_n$, and write $\m_n$ for the maximal ideal of $\Phi_n$ and $U_n=1+\m_n$. The extensions $\Phi_n/\Phi$ are totally ramified, and the Lubin--Tate character gives
\[
\kappa\colon\Gal(\Phi_\infty/\Phi)\xrightarrow{\ \sim\ }\OO^\times,\qquad \Gal(\Phi_n/\Phi)\simeq(\OO/\varpi^{n+2}\OO)^\times,
\]
with $\gamma(w)=[\kappa(\gamma)]_\cF w$ for $w\in\cF[\varpi^\infty]$. Fix a generator $v=(v_n)_n$ of the Tate module $T_\varpi\cF$, so that $v_n$ is a primitive $\varpi^{n+2}$-torsion point and $[\varpi]_\cF v_{n+1}=v_n$; a particular choice is made in \S\ref{sec:curve}. We fix an algebraic closure $\overline\Q_2$ of $\Phi_\infty$, write $\overline\Z_2$ for its valuation ring, and let characters take values in its roots of unity.

\medskip
Since $\OO^\times=\mu_3\times(1+2\OO)$, we put
\[
C=\{\pm1\},\qquad \Delta=\mu_3\times C\simeq\mu_6,\qquad G=\OO^\times/\Delta\simeq(1+2\OO)/C .
\]

\begin{lemma}\label{lem:split}
The $2$-adic logarithm induces an $\Fr$-equivariant isomorphism
\[
\log\colon G\xrightarrow{\ \sim\ }2\Z_2\oplus2\Z_2\sqrt{-3},
\]
on whose summands $\Fr$ acts by $+1$ and $-1$. Hence $G=G^+\oplus G^-$ with $G^\pm\simeq\Z_2$ the $\pm1$-eigenspaces of $\Fr$, and $[\sqrt{-3}]$ topologically generates $G^+$. For $m\ge2$ the image of $1+2^m\OO$ in $G^-$ is $2^{m-2}G^-$.
\end{lemma}

\begin{proof}
The kernel of $\log$ on $1+2\OO$ is $C$. Since $\log(1+4\OO)=4\OO$ and $(1+2\OO)/C(1+4\OO)$ has order $2$, generated by $\sqrt{-3}$, the image is $\Z_2\log\sqrt{-3}+4\OO$. Here $\log\sqrt{-3}=\tfrac12\log(-3)\in\Q_2$ has valuation $1$, so the image is $2\Z_2+4\Z_2\zeta_3$, and $4\zeta_3=2\sqrt{-3}-2$ rewrites it as $2\Z_2\oplus2\Z_2\sqrt{-3}$. Finally $2^m\OO=2^m\Z_2+2^{m-1}\Z_2(\sqrt{-3}-1)$ projects to $2^{m-1}\Z_2\sqrt{-3}=2^{m-2}\cdot2\Z_2\sqrt{-3}$ along $2\Z_2$.
\end{proof}

Thus, once its torsion $C$ is removed, the integral logarithm lattice splits into the eigenspaces of $\Fr$, although the idempotents $(1\pm\Fr)/2$ are not integral. The additive lattice $\OO$ does not split in this way: $\Z_2\oplus\Z_2\sqrt{-3}$ has index $2$ in $\OO$, and this index accounts for the shift in the conductor exponent below.

Put $\Theta_\infty=\Phi_\infty^\Delta$, so that $\Gal(\Theta_\infty/\Phi)=G$ through $\kappa$, put $\Psi_\infty=\Theta_\infty^{G^+}$, let $\Psi_n$ be its layer of degree $2^n$ over $\Phi$, and put $\Gamma_n=\Gal(\Psi_n/\Phi)$. Characters of $G^-=\Gal(\Psi_\infty/\Phi)$ are regarded, through $\kappa$ and the projection $G\to G^-$, as characters of $\Gal(\Phi_\infty/\Phi)$; we call them anticyclotomic. Let $\sigma=[\sqrt{-3}]$, fix a topological generator $\tau$ of $G^-$, and put
\[
\Lambda_2=\OO[[G]]\simeq\OO[[S,T]],\qquad\Lambda=\OO[[G^-]]\simeq\OO[[T]],
\]
with $\sigma\mapsto1+S$ and $\tau\mapsto1+T$. For a nontrivial finite anticyclotomic character $\chi$ let $a(\chi)$ be the least $m\ge1$ such that $\chi$ is trivial on $\kappa^{-1}(1+\varpi^m\OO)$; by local class field theory this is the exponent of the conductor of $\chi$. Put $a(\mathbf1)=0$.

\begin{lemma}\label{lem:cond}
An anticyclotomic character $\chi$ of exact order $2^n\ge2$ has $a(\chi)=n+2$.
\end{lemma}

\begin{proof}
By Lemma~\ref{lem:split} the image of $1+2^m\OO$ in $G^-$ is $2^{m-2}G^-$ for $m\ge2$, and it is all of $G^-$ for $m=1$, as $1+2\OO$ surjects onto $G$. A character of $G^-\simeq\Z_2$ of exact order $2^n$ is trivial on $2^{m-2}G^-$ exactly when $m\ge n+2$.
\end{proof}

\begin{lemma}\label{lem:global}
Let $K$ be an imaginary quadratic field of class number one in which $2$ is inert, $\mathfrak p=2\OO_K$, $K_\infty$ the anticyclotomic $\Z_2$-extension of $K$ with layers $K_n$, and $\Gamma_K=\Gal(K_\infty/K)$. Then $K_\mathfrak p=\Phi$, the prime $\mathfrak p$ is totally ramified in $K_\infty/K$, the local reciprocity map at $\mathfrak p$ induces $G^-\xrightarrow{\sim}\Gamma_K$, and the completion of $K_n$ at the prime above $\mathfrak p$ is $\Psi_n$. A character of $\Gamma_K$ of exact order $2^n\ge2$ has conductor $\mathfrak p^{n+2}$.
\end{lemma}

\begin{proof}
As $d_K\equiv5\pmod8$, one has $K_\mathfrak p=\Phi$. Since $h_K=1$, class field theory identifies the Galois group over $K$ of the ring class fields of $2$-power conductor with $\OO^\times/\Z_2^\times\OO_K^\times$, through the local reciprocity map at $\mathfrak p$; in particular $\mathfrak p$ is totally ramified in that tower.

 As $\OO_K^\times\subseteq\Delta$ and $\Z_2^\times=C(1+4\Z_2)$, the pro-$2$ part of this group is $G$ modulo the image of $1+4\Z_2$, which under $\log$ is $4\Z_2\subseteq2\Z_2$. Its maximal torsion-free quotient is therefore $G/G^+=G^-$, and this is $\Gamma_K$.

 Characters of $\Gamma_K$ are trivial on $\mathbb A_\Q^\times$, so their components at $\mathfrak p$ are trivial on $\Q_2^\times\ni\varpi$ and factor on $\OO^\times$ through $G\to G^-$; hence the completion of $K_\infty$ lies in $\Phi_\infty$ and is $\Psi_\infty$, the layers corresponding. The conductor statement is Lemma~\ref{lem:cond}.
\end{proof}

\medskip

We now establish the freeness of the twisted local unit modules. Let $c=-1$ be the generator of $C$, put $L_\infty=\Phi_\infty^C$, so that $\Gal(L_\infty/\Phi)\simeq\mu_3\times G$, and put $L_n=\Phi_n^C$ and $U_{L_n}=1+\m_{L_n}$.

 Choose a torsion-free complement $H$ to $C$ in $1+2\OO$ and put $\widetilde\Lambda_2=\OO[[1+2\OO]]$; the quotient map identifies $H$ with $G$, and hence $\widetilde\Lambda_2\simeq\Lambda_2[C]$. Let $\omega_3=\kappa|_{\mu_3}$ and let $e_{\omega_3}=\tfrac13\sum_{\zeta\in\mu_3}\omega_3(\zeta)^{-1}\zeta$, an integral idempotent. Define
\[
\Ut_\infty=\varprojlim_n\bigl(U_n\otimes_{\Z_2}\OO\bigr),\qquad M_n=e_{\omega_3}\bigl(U_n\otimes_{\Z_2}\OO\bigr),\qquad M_\infty=\varprojlim_nM_n=e_{\omega_3}\Ut_\infty,
\]
and $U^{(\omega_3)}_{L,\infty}=\varprojlim_ne_{\omega_3}(U_{L_n}\otimes_{\Z_2}\OO)$, the transition maps being the norms. Wintenberger's theorem \cite[p.~91, Th\'eor\`eme (i), (iii)]{Win}, valid for every prime, describes such modules away from the character through which the Galois group acts on the $2$-power roots of unity of the tower. That character is trivial on $\mu_3$, as $N_{\Phi/\Q_2}(\mu_3)=1$, whereas $\omega_3$ is not, so \cite{Win} gives
\begin{equation}\label{eq:wint}
U^{(\omega_3)}_{L,\infty}\simeq\Lambda_2^{\,2}.
\end{equation}

\begin{lemma}\label{lem:tateC}
For every $n\ge0$ and every $i\in\Z$ one has $\Hh^i(C,M_n)=0$.
\end{lemma}

\begin{proof}
The extension $\Phi_n/L_n$ is totally ramified of degree $2$ with group $C$. Local class field theory gives $\Hh^0(C,\OO^\times_{\Phi_n})\simeq\Z/2\Z$, and the valuation sequence with Hilbert's Theorem~90 gives $H^1(C,\OO^\times_{\Phi_n})\simeq\Z/2\Z$; by periodicity $\Hh^i(C,\OO^\times_{\Phi_n})\simeq\Z/2\Z$ for all $i$, and the same holds for $U_n$, the quotient $\OO^\times_{\Phi_n}/U_n\simeq\F_4^\times$ having odd order. The group $\mu_3$ acts on $\Hh^i(C,U_n)\simeq\Z/2\Z$ trivially, as $\Z/2\Z$ has no nontrivial automorphism, hence trivially on $\Hh^i(C,U_n\otimes_{\Z_2}\OO)=\Hh^i(C,U_n)\otimes_{\Z_2}\OO$, and $e_{\omega_3}$ kills these groups.
\end{proof}

\begin{lemma}\label{lem:tateinf}
For every $i\in\Z$ one has $\Hh^i(C,M_\infty)=0$.
\end{lemma}

\begin{proof}
It suffices to treat degrees $0$ and $-1$. If $x=(x_n)_n\in M_\infty^C$, then for every $N$ Lemma~\ref{lem:tateC} gives $y_N\in M_N$ with $(1+c)y_N=x_N$. The sets $\{y\in M_N:(1+c)y=x_N\}$ are therefore nonempty, compact, and carried into one another by the norms, so their inverse limit is nonempty: there is a norm-compatible system $y=(y_n)_n$ with $(1+c)y=x$, and $\Hh^0(C,M_\infty)=0$. The same argument with $c-1$ gives $\ker(1+c)=(c-1)M_\infty$, hence $\Hh^{-1}(C,M_\infty)=0$.
\end{proof}

Taking $C$-invariants commutes with the inverse limit, and $(U_n\otimes_{\Z_2}\OO)^C=U_{L_n}\otimes_{\Z_2}\OO$, the norm from $L_{n+1}$ to $L_n$ being the restriction of the norm from $\Phi_{n+1}$ to $\Phi_n$. Consequently
\begin{equation}\label{eq:MC}
M_\infty^C=U^{(\omega_3)}_{L,\infty}\simeq\Lambda_2^{\,2}.
\end{equation}

\begin{proposition}\label{prop:M}
One has $M_\infty\simeq\widetilde\Lambda_2^{\,2}$.
\end{proposition}

\begin{proof}
Lemma~\ref{lem:tateinf} identifies $(M_\infty)_C$ with $M_\infty^C$ through the norm, and hence with $\Lambda_2^2$ by \eqref{eq:MC}. Choose $x_1,x_2\in M_\infty$ lifting a $\Lambda_2$-basis. Since $\widetilde\Lambda_2$ is complete local with maximal ideal $\m_{\Lambda_2}\widetilde\Lambda_2+(c-1)\widetilde\Lambda_2$, the topological Nakayama lemma for the compact $\widetilde\Lambda_2$-module $M_\infty$ gives a surjection $\widetilde\Lambda_2^2\to M_\infty$, $(a_1,a_2)\mapsto a_1x_1+a_2x_2$. If $\mathcal K$ is its kernel, taking $C$-coinvariants gives the exact sequence
\[
H_1(C,M_\infty)\longrightarrow\mathcal K_C\longrightarrow(\widetilde\Lambda_2^2)_C\longrightarrow(M_\infty)_C\longrightarrow0 .
\]
Here $H_1(C,M_\infty)\simeq\Hh^{-2}(C,M_\infty)=0$, and the third map is a surjection between free $\Lambda_2$-modules of rank $2$, hence an isomorphism. Thus $\mathcal K=(c-1)\mathcal K$, and $\mathcal K=0$ by Nakayama's lemma.
\end{proof}

Let $T_\varpi\cF^{\otimes-1}$ be the $\OO$-dual of $T_\varpi\cF$,
put $N_\infty=M_\infty\otimes_\OO T_\varpi\cF^{\otimes-1}$
with $C$ acting diagonally, and define
\[
U_\infty^*:=(N_\infty)_C.
\]
Since $\mu_3$ acts on $M_\infty$ through $\omega_3$ and on
$T_\varpi\cF^{\otimes-1}$ through $\omega_3^{-1}$,
$U^*_\infty$ is the module of $\Delta$-coinvariants of
$\Ut_\infty\otimes_\OO T_\varpi\cF^{\otimes-1}$, and
$\Lambda_2$ acts on it.

Twisting by $\kappa^{-1}$ amounts to the continuous ring automorphism
$h\mapsto\kappa(h)^{-1}h$ of $\widetilde\Lambda_2$.
Proposition~\ref{prop:M} therefore shows that
$N_\infty$, with its diagonal action, is free of rank $2$
over $\widetilde\Lambda_2$, so its $C$-coinvariants are free
of rank $2$ over
$\widetilde\Lambda_2/(c-1)\widetilde\Lambda_2\simeq\Lambda_2$:
\begin{equation}\label{eq:free}
U^*_\infty\simeq\Lambda_2^{\,2}.
\end{equation}
Put $V^*_\infty=U^*_\infty/(\sigma-1)U^*_\infty$.
Since $\Lambda_2/(\sigma-1)\Lambda_2\simeq\Lambda$,
\begin{equation}\label{eq:freeV}
V^*_\infty\simeq\Lambda^2.
\end{equation}

\medskip

We next define the Coates--Wiles derivatives and use them to formulate the signed decomposition. Every element of $\Ut_\infty\otimes_\OO T_\varpi\cF^{\otimes-1}$ is a sum of tensors $x=u\otimes a\otimes v^{\otimes-1}$ with $u=(u_n)_n\in\varprojlim_nU_n$ and $a\in\OO$, where $v^{\otimes-1}$ is the basis dual to $v$. For such $x$ let $f_u\in\OO[[X]]^\times$ be the Coleman power series with $f_u(v_n)=u_n$, whose construction \cite{Co} is valid for every prime, let $D=\lambda'(X)^{-1}d/dX$ be the invariant derivation of $\cF$, and put
\[
\delta(x)=a\,(D\log f_u)(0),\qquad \delta_n(x)=a\,(D\log f_u)(v_n)\in\Phi_n ,
\]
extended $\OO$-linearly to $\Ut_\infty\otimes_\OO T_\varpi\cF^{\otimes-1}$. As $f_{gu}(X)=f_u([\kappa(g)]_\cF X)$ and $D(h\circ[\alpha]_\cF)=\alpha\,(Dh)\circ[\alpha]_\cF$, the twist gives
\[
\delta_n(gx)=g\bigl(\delta_n(x)\bigr),\qquad \delta(gx)=\delta(x)\qquad\bigl(g\in\Gal(\Phi_\infty/\Phi)\bigr).
\]

\begin{lemma}\label{lem:colnorm}
For $x\in\Ut_\infty\otimes_\OO T_\varpi\cF^{\otimes-1}$ and $n\ge0$,
\[
\Tr_{\Phi_{n+1}/\Phi_n}\delta_{n+1}(x)=\varpi\,\delta_n(x),\qquad \Tr_{\Phi_0/\Phi}\delta_0(x)=\varpi(\varpi-1)\,\delta(x).
\]
\end{lemma}

\begin{proof}
Let $f=f_u$, so that $f([\varpi]_\cF X)=\prod_{R\in\cF[\varpi]}f(X+_\cF R)$. Applying $D\log$ and using that $D$ is translation invariant,
\[
\sum_{R\in\cF[\varpi]}(D\log f)(X+_\cF R)=\varpi\,(D\log f)([\varpi]_\cF X),
\]
and by iteration $\sum_{R\in\cF[\varpi^k]}(D\log f)(X+_\cF R)=\varpi^k(D\log f)([\varpi^k]_\cF X)$. The conjugates of $v_{n+1}$ over $\Phi_n$ are the points $v_{n+1}+_\cF R$ with $R\in\cF[\varpi]$, which gives the first identity. The conjugates of $v_0$ over $\Phi$ are the primitive $\varpi^2$-torsion points, and the sums over $\cF[\varpi^2]$ and over $\cF[\varpi]$ at $X=0$ differ by $(\varpi^2-\varpi)(D\log f)(0)$, which gives the second.
\end{proof}

For a finite anticyclotomic character $\chi$, choose $n$ such that $\chi$ factors through $\Gal(\Phi_n/\Phi)$ and put
\[
\delta_\chi(x)=\frac{1}{\varpi^{n+2}}\sum_{\gamma\in\Gal(\Phi_n/\Phi)}\chi(\gamma)\,\delta_n(x)^\gamma ,
\]
an element of $\overline\Q_2$. Here $\Gal(\Phi_n/\Phi)$ acts on $\delta_n(x)$ and not on the values of $\chi$, so $\delta_\chi(x)$ lies in the compositum of $\Phi_n$ with $\Phi_\chi=\Phi(\chi)$, the field generated over $\Phi$ by the values of $\chi$, and in general not in $\Phi_\chi$. By Lemma~\ref{lem:colnorm} this does not depend on $n$, and for the trivial character
\begin{equation}\label{eq:delta1}
\delta_{\mathbf1}=(1-\varpi^{-1})\,\delta=\tfrac32\,\delta .
\end{equation}
Moreover $\delta_\chi(gx)=\chi(g)^{-1}\delta_\chi(x)$ for $g\in\Gal(\Phi_\infty/\Phi)$. Since $\chi$ is trivial on $\Delta$, both $\delta$ and $\delta_\chi$ factor through $U^*_\infty$; since $\chi(\sigma)=1$, both factor further through $V^*_\infty$.

Let $\Xi$ be the set of finite anticyclotomic characters, and let $\Xi^+$ and $\Xi^-$ consist of the characters with $a(\chi)$ even and odd respectively. Define
\[
V^{*,\pm}_\infty=\{x\in V^*_\infty:\ \delta_\chi(x)=0\ \text{for all }\chi\in\Xi^\mp\}.
\]

\begin{conjecture}[Rubin's conjecture at $p=2$]\label{conj}
$V^*_\infty=V^{*,+}_\infty\oplus V^{*,-}_\infty$.
\end{conjecture}

\begin{remark}\label{rem:inv}
Since $c$ acts by $-1$ on $T_\varpi\cF^{\otimes-1}$, twisting
interchanges the operators $1+c$ and $1-c$.
Lemma~\ref{lem:tateinf} therefore gives
$\Hh^i(C,N_\infty)=0$ for all $i$, and the norm induces a
$\Lambda_2$-linear isomorphism
\[
\nu_C\colon U_\infty^*=(N_\infty)_C
\xrightarrow{\ \sim\ }N_\infty^C,
\qquad
\overline{x}\longmapsto x+cx.
\]
Here
\[
N_\infty^C
=\bigl(\Ut_\infty\otimes_\OO
T_\varpi\cF^{\otimes-1}\bigr)^\Delta
\]
is the usual invariant model.

The derivatives $\delta_\chi$, interpreted on coinvariants
by descent and on invariants by restriction, satisfy
\[
\delta_\chi\bigl(\nu_C(\overline{x})\bigr)
=\delta_\chi(x+cx)
=2\delta_\chi(\overline{x}),
\]
since every finite anticyclotomic character $\chi$ is
trivial on $C$. The norm isomorphism induces an isomorphism
on $G^+$-coinvariants. Since multiplication by $2$ is
injective on $\overline{\Q}_2$, the displayed identity
shows that this induced isomorphism identifies the signed
submodules. Thus the decomposition proved
below is equivalent to Rubin's conjecture in its invariant
formulation.
\end{remark}

\section{Kummer theory}\label{sec:kummer}

We construct the Kummer pairing between formal-group points on the anticyclotomic tower and the twisted local units, and establish the properties of the signed submodules. Choosing $v$ identifies $\cF[\varpi^\infty]$ with $\Phi/\OO$; canonically, $\cF[\varpi^\infty]\simeq T_\varpi\cF\otimes_\OO\Phi/\OO$ as Galois modules.

\begin{lemma}\label{lem:tors}
One has $\cF[\varpi^\infty](\Theta_\infty)=0$; in particular $\cF(\m_{\Theta_\infty})$ and $\cF(\m_{\Psi_\infty})$ have no $\varpi$-torsion, and $\lambda$ is injective on them. Moreover
\begin{equation}\label{eq:vanishpsi}
H^1\bigl(\Psi_\infty,\cF(\m_{\overline\Q_2})\bigr)=0 .
\end{equation}
\end{lemma}

\begin{proof}
A nonzero point of $\cF[\varpi]$ generates over $\Phi$ the extension $\Phi(\cF[\varpi])$, of degree $3$, whereas $\Theta_\infty/\Phi$ is pro-$2$. The extension $\Psi_\infty/\Phi$ is a ramified $\Z_2$-extension by Lemma~\ref{lem:cond}, hence deeply ramified, and by a theorem of Coates and Greenberg \cite[Thm.~3.1, Cor.~3.2]{CG}, valid in every residue characteristic, $H^1(L_\infty,\cG(\m_{\overline L}))=0$ for every deeply ramified algebraic extension $L_\infty$ of a finite extension $L$ of $\Q_p$ and every formal group $\cG$ of finite height over the ring of integers of $L$; this is \eqref{eq:vanishpsi}.
\end{proof}

\begin{proposition}\label{prop:pair}
The Kummer sequence and local class field theory induce a perfect $G^-$-equivariant pairing between the discrete module $\cF(\m_{\Psi_\infty})\otimes_\OO\Phi/\OO$ and the compact module $V^*_\infty$,
\begin{equation}\label{eq:pairing}
\langle\ ,\ \rangle\colon\ \cF(\m_{\Psi_\infty})\otimes_\OO\Phi/\OO\ \times\ V^*_\infty\longrightarrow\Phi/\OO .
\end{equation}
\end{proposition}

\begin{proof}
By the Kummer sequence and \eqref{eq:vanishpsi}, $\cF(\m_{\Psi_\infty})\otimes_\OO\Phi/\OO\simeq H^1(\Psi_\infty,\cF[\varpi^\infty])$. We pass from $\Psi_\infty$ to the full Lubin--Tate tower in two steps. By Lemma~\ref{lem:tors} and inflation--restriction, restriction gives
\[
H^1(\Psi_\infty,\cF[\varpi^\infty])\simeq H^1(\Theta_\infty,\cF[\varpi^\infty])^{G^+}.
\]
If $\gamma$ generates $\Delta$, then $\kappa(\gamma)$ is a primitive sixth root of unity. Its reduction modulo $2$ has order $3$, so $\kappa(\gamma)-1\in\OO^\times$. Thus $\gamma-1$ is bijective on $\cF[\varpi^\infty]$ and $H^i(\Delta,\cF[\varpi^\infty])=0$ for all $i$; inflation--restriction again gives
\[
H^1(\Theta_\infty,\cF[\varpi^\infty])\simeq H^1(\Phi_\infty,\cF[\varpi^\infty])^\Delta.
\]

As $G_{\Phi_\infty}$ acts trivially on $\cF[\varpi^\infty]$, one has $H^1(\Phi_\infty,\cF[\varpi^\infty])=\Hom_{\mathrm{cont}}(G_{\Phi_\infty}^{\mathrm{ab}},\cF[\varpi^\infty])$, and local class field theory identifies $G_{\Phi_\infty}^{\mathrm{ab}}$ with $\varprojlim_n\widehat{\Phi_n^\times}$ under the norms. The tower is totally ramified, so the valuation maps at successive levels are compatible with the identity on $\widehat\Z$. Exactness of inverse limits of compact groups therefore gives
\[
0\longrightarrow\varprojlim_n\OO_{\Phi_n}^\times\longrightarrow
\varprojlim_n\widehat{\Phi_n^\times}\longrightarrow\widehat\Z\longrightarrow0.
\]
This sequence splits as profinite groups, and the Galois action on $\widehat\Z$ is trivial.

 Applying $\Hom_{\mathrm{cont}}(-,\cF[\varpi^\infty])$ and taking $\Delta$-invariants, the term $\Hom(\widehat\Z,\cF[\varpi^\infty])=\cF[\varpi^\infty]$ contributes nothing, its $\Delta$-cohomology vanishing in degrees $0$ and $1$. As $\varprojlim_n\OO^\times_{\Phi_n}=\mu_3\times\varprojlim_nU_n$ and $\cF[\varpi^\infty]$ is $2$-primary, the residue-field factor contributes no homomorphisms. The identification $\cF[\varpi^\infty]=T_\varpi\cF\otimes_\OO\Phi/\OO$ transfers the action on the target to the domain by twisting with $T_\varpi\cF^{\otimes-1}$. Extending scalars on the units from $\Z_2$ to $\OO$, we obtain
\[
\begin{aligned}
H^1(\Phi_\infty,\cF[\varpi^\infty])^\Delta&\simeq\Hom_{\OO}\bigl(\Ut_\infty,\cF[\varpi^\infty]\bigr)^\Delta\\
&\simeq\Hom_\OO\bigl((\Ut_\infty\otimes_\OO T_\varpi\cF^{\otimes-1})_\Delta,\Phi/\OO\bigr)=\Hom_\OO(U^*_\infty,\Phi/\OO),
\end{aligned}
\]
all homomorphisms being continuous. Taking $G^+$-invariants replaces $U^*_\infty$ by its $G^+$-coinvariants $V^*_\infty$.
\end{proof}

The following explicit reciprocity law expresses the Kummer pairing in terms of the Coates--Wiles derivatives.

\begin{theorem}\label{thm:erl}
Let $y\in\cF(\m_{\Psi_n})$, let $x\in V^*_\infty$, and let $\widetilde x\in\Ut_\infty\otimes_\OO T_\varpi\cF^{\otimes-1}$ lift $x$. For $r\ge0$ and every sufficiently large $m$,
\begin{equation}\label{eq:erl}
\bigl\langle y\otimes\varpi^{-r},x\bigr\rangle=\varpi^{-m-r-2}\Tr_{\Phi_m/\Phi}\bigl(\delta_m(\widetilde x)\,\lambda(y)\bigr)\quad\text{in }\Phi/\OO .
\end{equation}
\end{theorem}

\begin{proof}
This is the explicit reciprocity law for Lubin--Tate groups \cite{Wi}, \cite[Thm.~I.4.2]{dS}, applied at the layer $\Phi_m=\Phi(\cF[\varpi^{m+2}])$ with the generator $v_m$ of $\cF[\varpi^{m+2}]$, the logarithm $\lambda$ normalised by $\lambda'(0)=1$ and the invariant derivation $D$ dual to $d\lambda$, and transported through the identifications in the proof of Proposition~\ref{prop:pair}. Two lifts differ by a sum of elements $(g-1)z$ with $g\in\Gal(\Phi_\infty/\Psi_\infty)$ and $z\in\Ut_\infty\otimes_\OO T_\varpi\cF^{\otimes-1}$, and $\Tr_{\Phi_m/\Phi}\bigl((\delta_m(z)^g-\delta_m(z))\lambda(y)\bigr)=0$ because $g$ fixes $\lambda(y)$; by Lemma~\ref{lem:colnorm} the right-hand side does not depend on $m$.
\end{proof}

\medskip

We now introduce the signed submodules of $\cF(\m_{\Psi_\infty})$ and relate them to those of $V^*_\infty$ via the Kummer pairing. For a finite anticyclotomic character $\chi$ and $y\in\cF(\m_{\Psi_\infty})$, choose $n$ with $y\in\cF(\m_{\Psi_n})$ and $\chi$ factoring through $\Gamma_n$, and put
\[
\lambda_\chi(y)=\sum_{\gamma\in\Gamma_n}\chi^{-1}(\gamma)\,\lambda(y)^\gamma ,
\]
an element of $\overline\Q_2$. A change of $n$ multiplies $\lambda_\chi(y)$ by a power of $2$, so its vanishing is well defined, and $\lambda_\chi(y^\gamma)=\chi(\gamma)\lambda_\chi(y)$. Define
\[
A^\pm=\{y\in\cF(\m_{\Psi_\infty}):\ \lambda_\chi(y)=0\ \text{for all }\chi\in\Xi^\pm\},
\]
and $A^\pm_n=A^\pm\cap\cF(\m_{\Psi_n})$. The sign on $A^\pm$ records the characters that annihilate it, so $A^+$ is supported on $\Xi^-$ and $A^-$ on $\Xi^+$; by Lemma~\ref{lem:cond}, a character of exact order $2^n$ lies in $\Xi^+$ if $n$ is even and in $\Xi^-$ if $n$ is odd.

 Being kernels of $\OO$-linear maps into torsion-free modules, $A^\pm$ are saturated in $\cF(\m_{\Psi_\infty})$, so that $A^\pm\otimes_\OO\Phi/\OO\to\cF(\m_{\Psi_\infty})\otimes_\OO\Phi/\OO$ is injective; we regard these as submodules. Likewise $\cF(\m_{\Psi_m})$ is saturated in $\cF(\m_{\Psi_\infty})$ for every $m$: if $\varpi^ry\in\cF(\m_{\Psi_m})$, then $y$ is fixed by $\Gal(\Psi_\infty/\Psi_m)$, as $\cF(\m_{\Psi_\infty})$ is torsion-free. We write $\Tr^\cF$ for traces of points of $\cF$, taken with respect to its group law.

\begin{lemma}\label{lem:base}
$\cF(\m_\Phi)\subseteq A^-$ and $\cF(\m_\Phi)\cap A^+=0$.
\end{lemma}

\begin{proof}
For $y\in\cF(\m_\Phi)$ and $\chi$ nontrivial, $\lambda_\chi(y)=\lambda(y)\sum_\gamma\chi^{-1}(\gamma)=0$, and every $\chi\in\Xi^-$ is nontrivial; so $y\in A^-$. For the trivial character, which lies in $\Xi^+$, $\lambda_{\mathbf1}(y)=|\Gamma_n|\lambda(y)$, nonzero for $y\ne0$.
\end{proof}

\begin{lemma}\label{lem:trace}
Let $y\in\cF(\m_{\Psi_m})$ and $0\le r\le m$. Then $\lambda_\chi(y)=0$ for every character $\chi$ of $\Gamma_m$ of exact order $2^r$ if and only if $\Tr^\cF_{\Psi_m/\Psi_r}y\in\cF(\m_{\Psi_{r-1}})$, the condition for $r=0$ being $\Tr^\cF_{\Psi_m/\Phi}y=0$. Consequently $y\in A^+$ if and only if this holds for every even $r\le m$, and $y\in A^-$ if and only if it holds for every odd $r\le m$, characters not factoring through $\Gamma_m$ vanishing on $y$ automatically.
\end{lemma}

\begin{proof}
Let $e_k\in\Phi[\Gamma_m]$ be the idempotent attached to the characters of exact order $2^k$. Then $\lambda(\Tr^\cF_{\Psi_m/\Psi_r}y)=\Tr_{\Psi_m/\Psi_r}\lambda(y)=2^{m-r}\sum_{k\le r}e_k\lambda(y)$. For $r\ge1$, as $\lambda$ is injective and Galois-equivariant, $\Tr^\cF_{\Psi_m/\Psi_r}y$ lies in $\cF(\m_{\Psi_{r-1}})$ exactly when its logarithm is fixed by $\Gal(\Psi_r/\Psi_{r-1})$, that is, when $e_r\lambda(y)=0$; for $r=0$ the trace vanishes exactly when $e_0\lambda(y)=0$. The last assertion follows from Lemma~\ref{lem:cond}: a character of exact order $2^r\ge2$ has $a(\chi)=r+2\equiv r\pmod2$.
\end{proof}

\begin{lemma}\label{lem:AA}
One has $A^+\cap A^-=0$ and
\begin{equation}\label{eq:span}
A^+\otimes_\OO\Phi/\OO+A^-\otimes_\OO\Phi/\OO=\cF(\m_{\Psi_\infty})\otimes_\OO\Phi/\OO .
\end{equation}
\end{lemma}

\begin{proof}
If $y\in A^+\cap A^-$ lies in $\cF(\m_{\Psi_m})$, every $\lambda_\chi(y)$ vanishes on $\Gamma_m$, so $\lambda(y)=0$ by Fourier inversion and $y=0$ by Lemma~\ref{lem:tors}.

For the spanning, put $\nu_r=\sum_{\gamma\in\Gal(\Psi_m/\Psi_r)}\gamma$ for $0\le r\le m$. The projector onto the characters of exact order $2^r$ is $2^{r-m}\nu_r-2^{r-1-m}\nu_{r-1}$, with $\nu_{-1}=0$, so the sums $\varepsilon_{\rm even}$ and $\varepsilon_{\rm odd}$ of these projectors over even and odd $r$ satisfy $2^m\varepsilon_{\rm even},2^m\varepsilon_{\rm odd}\in\OO[\Gamma_m]$; for instance,
$$
2^m\varepsilon_{\rm even}=\nu_0+\sum_{\substack{2\le r\le m\\ r\ \mathrm{even}}}\bigl(2^r\nu_r-2^{\,r-1}\nu_{r-1}\bigr).
$$
 By Lemmas~\ref{lem:cond} and~\ref{lem:trace}, for $y\in\cF(\m_{\Psi_m})$ one has $[2^m\varepsilon_{\rm odd}]_\cF\,y\in A^+$ and $[2^m\varepsilon_{\rm even}]_\cF\,y\in A^-$, with sum $[2^m]_\cF\,y$. Given $s\in\Phi/\OO$, choose $s'$ with $2^ms'=s$; then $y\otimes s=[2^m\varepsilon_{\rm odd}]_\cF\,y\otimes s'+[2^m\varepsilon_{\rm even}]_\cF\,y\otimes s'$.
\end{proof}

\begin{proposition}\label{prop:orth}
Under \eqref{eq:pairing} the annihilator of $A^\pm\otimes_\OO\Phi/\OO$ is $V^{*,\pm}_\infty$.
\end{proposition}

\begin{proof}
We treat the plus case. Let $y\in\cF(\m_{\Psi_n})$ and $x\in V^*_\infty$. Expand the trace in \eqref{eq:erl} as a sum over $\Gal(\Phi_m/\Phi)$ for $m$ sufficiently large. If $\gamma$ is in this group and $\bar\gamma$ is its image in $\Gamma_n$, Fourier inversion gives
\[
\lambda(y)^\gamma=\frac1{|\Gamma_n|}\sum_\chi\chi(\bar\gamma)\lambda_\chi(y),
\]
with $\chi$ running over the characters of $\Gamma_n$. Substitution into the trace and the definition of $\delta_\chi$ give, in $\Phi/\OO$, 
\begin{equation}\label{eq:fourier}
\bigl\langle y\otimes\varpi^{-r},x\bigr\rangle=\varpi^{-r}|\Gamma_n|^{-1}\sum_\chi\delta_\chi(x)\lambda_\chi(y).
\end{equation}
If $x\in V^{*,+}_\infty$ and $y\in A^+$, every summand vanishes, for $\chi\in\Xi^-$ by the first factor and for $\chi\in\Xi^+$ by the second.

Conversely, let $x$ annihilate $A^+\otimes\Phi/\OO$ and let $\chi\in\Xi^-$ factor through $\Gamma_m$. The image of $\lambda$ on $\cF(\m_{\Psi_m})$ is an open $\OO$-lattice in $\Psi_m$. By the normal basis theorem the $\chi$-component of $\Psi_m$ after extending scalars is nonzero, so we may choose $z\in\cF(\m_{\Psi_m})$ with $\lambda_\chi(z)\ne0$. Using the integral multiple of the odd projector from Lemma~\ref{lem:AA}, put
\[
y=[2^m\varepsilon_{\rm odd}]_\cF\,z\in A^+.
\]
Then $\lambda_\chi(y)=2^m\lambda_\chi(z)\ne0$.

Every conjugate $y^\gamma$ lies in $A^+$. Thus for every $r\ge1$ the right-hand side of \eqref{eq:fourier} for $y^\gamma$ is integral. Multiply these integral representatives by $\chi^{-1}(\gamma)$ and sum over $\Gamma_m$. Since $\lambda_{\chi'}(y^\gamma)=\chi'(\gamma)\lambda_{\chi'}(y)$, character orthogonality gives
\[
\varpi^{-r}\delta_\chi(x)\lambda_\chi(y)\in\overline\Z_2\qquad(r\ge1).
\]
Letting $r\to\infty$ gives $\delta_\chi(x)\lambda_\chi(y)=0$. Hence $\delta_\chi(x)=0$, and $x\in V^{*,+}_\infty$.
\end{proof}

An element of $V^{*,+}_\infty\cap V^{*,-}_\infty$ annihilates $A^+\otimes\Phi/\OO$ and $A^-\otimes\Phi/\OO$ by Proposition~\ref{prop:orth}, hence all of $\cF(\m_{\Psi_\infty})\otimes\Phi/\OO$ by \eqref{eq:span}; by perfectness,
\begin{equation}\label{eq:int}
V^{*,+}_\infty\cap V^{*,-}_\infty=0 .
\end{equation}

The following statement isolates what the global constructions of \S\S\ref{sec:curve}--\ref{sec:minus} must supply: an element of the plus part with unit derivative, and control of the minus part at the bottom of the tower.

\begin{proposition}\label{prop:crit}
Let $\xi\in V^{*,+}_\infty$ satisfy $\delta(\xi)\in\OO^\times$, and suppose that
\begin{equation}\label{eq:bottom}
\bigl(A^-\otimes_\OO\Phi/\OO\bigr)^{G^-}=\cF(\m_\Phi)\otimes_\OO\Phi/\OO .
\end{equation}
Then $V^*_\infty=\Lambda\xi\oplus V^{*,-}_\infty$ and $V^{*,+}_\infty=\Lambda\xi$, and both summands are free of rank one over $\Lambda$.
\end{proposition}

\begin{proof}
By Proposition~\ref{prop:orth} the annihilator of $V^{*,-}_\infty$ under \eqref{eq:pairing} is $A^-\otimes\Phi/\OO$, so the pairing induces a perfect pairing between $A^-\otimes\Phi/\OO$ and $V^*_\infty/V^{*,-}_\infty$. Invariants on one side are dual to coinvariants on the other, so \eqref{eq:bottom} gives
\[
\bigl(V^*_\infty/V^{*,-}_\infty\bigr)_{G^-}\simeq\Hom_\OO\bigl(\cF(\m_\Phi)\otimes\Phi/\OO,\Phi/\OO\bigr)\simeq\OO .
\]
Let $z$ generate $\cF(\m_\Phi)$, so that $z\in A^-$ by Lemma~\ref{lem:base} and $\lambda(z)$ generates $\lambda(\cF(\m_\Phi))=2\OO$. As $\lambda(z)\in\Phi$, Theorem~\ref{thm:erl} and the definition of $\delta_{\mathbf1}$ give
\[
\langle z\otimes\varpi^{-r},\xi\rangle=\varpi^{-r}\lambda(z)\,\delta_{\mathbf1}(\xi)
\quad\text{in }\Phi/\OO\qquad(r\ge1).
\]
Here $\mathrm{ord}(\lambda(z))=1$ and $\mathrm{ord}(\delta_{\mathbf1}(\xi))=\mathrm{ord}(\tfrac32\delta(\xi))=-1$ by \eqref{eq:delta1}. Thus
\[
\mathrm{ord}\bigl(\lambda(z)\delta_{\mathbf1}(\xi)\bigr)=1+(-1)=0.
\]
Consequently $\xi$ pairs with the generator $z\otimes\varpi^{-r}$ to $\varpi^{-r}$ times a unit, and its image generates $(V^*_\infty/V^{*,-}_\infty)_{G^-}$.

The quotient $V^*_\infty/V^{*,-}_\infty$ is a finitely generated compact $\Lambda$-module. Its $G^-$-coinvariants are obtained by quotienting by $\tau-1$. As $\Lambda$ is local with maximal ideal $(\varpi,\tau-1)$, Nakayama's lemma shows that the class of $\xi$ generates the quotient over $\Lambda$. Lifting to $V^*_\infty$ gives
\[
V^*_\infty=\Lambda\xi+V^{*,-}_\infty,
\]
and the sum is direct by \eqref{eq:int}.

 If $x\in V^{*,+}_\infty$, write $x=\ell\xi+x'$ with $x'\in V^{*,-}_\infty$; then $x'\in V^{*,+}_\infty\cap V^{*,-}_\infty=0$, so $V^{*,+}_\infty=\Lambda\xi$.

 As $\delta_{\mathbf1}(\xi)\ne0$, the cyclic module $\Lambda\xi$ is a nonzero submodule of the torsion-free module $V^*_\infty\simeq\Lambda^2$ over the domain $\Lambda$, hence free of rank one; and $V^{*,-}_\infty$, a direct summand of $\Lambda^2$, is projective over the local ring $\Lambda$, hence free, of rank one.
\end{proof}

\section{The elliptic unit}\label{sec:curve}

Let $E$ be the elliptic curve
\[
E\colon\ y^2+y=x^3-7
\]
over $\Q$, of conductor $27$ and discriminant $-3^9$; it is the curve 27a1 of Cremona's tables \cite{Cre}, labelled 27.a3 in \cite{LMFDB}. It has complex multiplication by the ring of integers $\OO_K$ of $K=\Q(\sqrt{-3})$, normalised so that $[\zeta_3](x,y)=(\zeta_3x,y)$; then $[\alpha]^*\omega_E=\alpha\,\omega_E$ for the N\'eron differential $\omega_E=dx/(2y+1)$. The prime $2$ is inert in $K$, with $K_\mathfrak p=\Phi$. Let $\phi$ be the Hecke character of $E$, so that $L(E,s)=L(\phi,s)$; it has conductor $(3)$, and $\phi((\alpha))=\alpha$ for $\alpha\in\OO_K$ with $\alpha\equiv1\pmod3$. Let $W(\phi)$ be its root number. For an ideal $\mathfrak b$ of $\OO_K$ prime to $3m$, the arithmetic Artin symbol $\sigma_\mathfrak b$ acts on $E[m]$ as $[\phi(\mathfrak b)]$, by the main theorem of complex multiplication \cite[Ch.~II]{dS}.

For a finite extension $L/\Phi$, we write $E(L)\otimes\Z_2$ for the $2$-adic completion $\varprojlim_r E(L)/2^rE(L)$ of the local points.

\begin{lemma}\label{lem:curve}
The curve $E$ has the following properties.
\begin{enumerate}[label=\textup{(\roman*)},itemsep=1pt]
\item $a_2(E)=0$, and the formal group $\widehat E$ is a Lubin--Tate formal group over $\OO$ for $\varpi=-2$. We take $\cF=\widehat E$.
\item $\overline E(\F_4)=\overline E[3]\simeq(\Z/3\Z)^2$. Consequently $E(L)\otimes\Z_2=\widehat E(\m_L)$ for every finite totally ramified extension $L/\Phi$.
\item $P_0=(3,4)\in E(\Q)$ has order $3$.
\item $L(E,1)/\Omega_E=1/3$, where $\Omega_E$ is the real period; in particular $W(\phi)=+1$. The period lattice of $\omega_E$ is $\Lambda_E=\Omega_E\OO_K$.
\end{enumerate}
\end{lemma}

\begin{proof}
Over $\F_2$ the equation reads $y^2+y=x^3+1$, and $y^2+y$ vanishes on $\F_2$, so the affine points are the two with $x=1$. Hence $\#E(\F_2)=3$ and $a_2=0$, so that $\mathrm{Frob}_2^2=-2$ and $\mathrm{Frob}_4=[-2]$ on $\overline E$. The complex multiplication is defined over $K\subseteq\Phi$, so $\OO=\OO_K\otimes\Z_2$ acts on $\widehat E$ over $\OO$; as $[-2]_{\widehat E}$ has derivative $-2$ at the origin and reduces to $\mathrm{Frob}_4$, it is $\equiv t^4\pmod2$ in the parameter $t=-x/y$, which is (i).

 Next $\overline E(\F_4)=\ker(\mathrm{Frob}_4-1)=\ker[-3]=\overline E[3]$, of order $9$. For $L/\Phi$ finite and totally ramified, reduction gives $0\to\widehat E(\m_L)\to E(L)\to\overline E(\F_4)\to0$, which proves (ii).

 The $x$-coordinate $3$ is a root of the $3$-division polynomial $3x(x^3-27)$, so $P_0$ has order $3$, which is (iii).

 The value $L(E,1)/\Omega_E=1/3$ is computed by modular symbols \cite{Cre}, and $L(E,1)\ne0$ forces $W(\phi)=+1$.

 Finally, as $(2y+1)^2=4x^3-27$, the lattice $\Lambda_E$ is the one with invariants $g_2=0$ and $g_3=27$. The lattice $\OO_K$ has $g_2(\OO_K)=0$, being stable under multiplication by $\zeta_3$, and $g_3(\OO_K)=\tfrac{8\pi^6}{27}E_6(\zeta_3)>0$, as the $q$-expansion of $E_6$ at $\zeta_3$, where $q=-e^{-\pi\sqrt3}$, shows. Hence $\Lambda_E=\Omega\OO_K$ with $\Omega=(g_3(\OO_K)/27)^{1/6}>0$, and $\Omega=\Omega_E$ because $\Lambda_E\cap\R=\Omega\Z$ and $E(\R)$ is connected.
\end{proof}

We fix embeddings of $\overline\Q$ into $\C$ and into $\overline\Q_2$, the latter inducing $K\subseteq\Phi$, and regard algebraic numbers and algebraic points through them; the roots of unity of $\overline\Q_2$ are thereby identified with those of $\overline\Q$, and anticyclotomic characters with characters of $\Gamma_K$ through Lemma~\ref{lem:global}. Let $\iota\colon\C/\Lambda_E\xrightarrow{\sim}E(\C)$ be the uniformisation with $\iota^*\omega_E=dz$; as $(2y+1)^2=4x^3-27$, one has $x\circ\iota=\wp(\,\cdot\,,\Lambda_E)$ and $(2y+1)\circ\iota=\wp'(\,\cdot\,,\Lambda_E)$. The invariant derivation $D$ of \S\ref{sec:local} is dual to $\omega_E$; on functions of $x$ it is $(2y+1)\,d/dx$, and through $\iota$ it is $d/dz$. The real points of order $3$ are $\iota(\Omega_E/3)$ and $\iota(2\Omega_E/3)$, and since $\wp'>0$ on $(\Omega_E/2,\Omega_E)$,
\[
\iota(2\Omega_E/3)=P_0 .
\]
From now on we take $v_n=\iota(\Omega_E/\varpi^{n+2})$ in \S\ref{sec:local}; these are algebraic points, primitive of order $\varpi^{n+2}$ and compatible under $[\varpi]$, hence a generator of $T_\varpi\cF$.

\medskip

We first determine the root numbers of the anticyclotomic twists of $E$.

\begin{proposition}\label{prop:rn}
Let $\chi$ be a character of $\Gamma_K$ of exact order $2^n\ge2$. Then $W(\phi\chi)=(-1)^nW(\phi)$.
\end{proposition}

\begin{proof}
Put $\phi^*=\phi|\cdot|^{-1/2}$, a unitary Hecke character whose restriction to $\mathbb A_\Q^\times$ is the quadratic character $\varrho$ of $K/\Q$, and compute local root numbers \cite{Ta} with respect to $\psi=\psi_\Q\circ\Tr_{K/\Q}$ for the standard additive character $\psi_\Q$. The character $\chi$ factors through the ring class tower of $K$, so it is trivial on $\mathbb A_\Q^\times$; it is unramified outside $2$ and trivial at the archimedean place. A finite place $w\nmid2$ of $K$ that is not split over $\Q$ is fixed by complex conjugation, which acts on $\Gamma_K$ by inversion; its Frobenius therefore equals its own inverse in the torsion-free group $\Gamma_K$, and $\chi_w$ is trivial. If $q=w\bar w$ splits, then $\chi_{\bar w}=\chi_w^{-1}$ and $\phi^*_{\bar w}=(\phi^*_w)^{-1}$ on $\Q_q^\times$, so the product of the two local root numbers is $(\phi^*\chi)_w(-1)=\phi^*_w(-1)$, as $\chi_w$ is unramified. It remains to compare the factors at $\mathfrak p$. There $\nu=\phi^*_\mathfrak p$ is unramified, with $\nu|_{\Q_2^\times}=\varrho_2$ the unramified quadratic character, so $\nu(2)=-1$; and $\mu=\chi_\mathfrak p$ is trivial on $\Q_2^\times$, factors on $\OO^\times$ through $G\to G^-$, and has $a(\mu)=n+2$, by Lemma~\ref{lem:global}. The additive character $\psi_\Phi=\psi_{\Q_2}\circ\Tr_{\Phi/\Q_2}$ has conductor $\OO$, as $\Phi/\Q_2$ is unramified. Hence $\varepsilon(\nu,\psi_\Phi)=1$ and $\varepsilon(\nu\mu,\psi_\Phi)=\nu(2)^{a(\mu)}\varepsilon(\mu,\psi_\Phi)$ \cite[\S3.2]{Ta}, while $\varepsilon(\mu,\psi_\Phi)=\mu(\sqrt{-3})$ by the theorem of Fr\"ohlich and Queyrut \cite{FQ}, as $\Tr_{\Phi/\Q_2}\sqrt{-3}=0$. Since $[\sqrt{-3}]\in G^+$, $\mu(\sqrt{-3})=1$, and $W(\phi\chi)/W(\phi)=(-1)^{n+2}$.
\end{proof}

\medskip

We construct the local unit from an explicit rational function, following \cite[Appendix]{Co91}, rather than by extracting a twelfth root; this is what makes the construction available at $p=2$.

Put $\eta=1+3\zeta_3$, a prime of $\OO_K$ of norm $7$ with $\eta\equiv1\pmod3$, and
\[
g(x)=x^3+\frac{81\zeta_3+54}{7}.
\]

\begin{lemma}\label{lem:eta}
The nonzero points of $E[\eta]$ are the six points $P$ with $g(x(P))=0$.
\end{lemma}

\begin{proof}
For such $P$ one has $x(P)\ne0$ and $x(P)^3\ne27,\,27/4$, so the three roots of $g$ give six points, and the $3$-division polynomial $3x(x^3-27)$ does not vanish on them. Reducing the multiplication-by-$3$ formulas of the model $(y+\tfrac12)^2=x^3-\tfrac{27}4$ modulo $g(x)$ and $\zeta_3^2+\zeta_3+1$ gives
\[
[3]P=\bigl(\zeta_3^2x(P),-y(P)-1\bigr)=[-\zeta_3^2]P .
\]
Hence $[\eta]P=P+[\zeta_3][3]P=P-P=O$. As $E[\eta]$ has seven points, the six points exhaust its nonzero elements.
\end{proof}

Following \cite[Appendix]{Co91} we consider the function
\[
\Upsilon=\frac{\beta}{g(x)},\qquad \beta=\frac{81(5+4\zeta_3)}{7}\in\OO^\times,
\]
the constant being a unit at $2$ because $N(5+4\zeta_3)=21$. Write $P_0+X$ for the sum in $E$ of $P_0$ and the point of $\widehat E$ with parameter $X$, put $f_\eta(X)=\Upsilon(P_0+X)$, and put $u_{\eta,n}=f_\eta(v_n)$.

\begin{lemma}\label{lem:distrib}
For every point $Q$ of $E$ one has $\prod_{R\in E[2]}\Upsilon(Q+R)=\Upsilon([-2]Q)$. Consequently $f_\eta\in\OO[[X]]^\times$, the units $u_{\eta,n}\in\OO_{\Phi_n}^\times$ are norm-compatible, and $f_\eta$ is their Coleman power series.
\end{lemma}

\begin{proof}
By Lemma~\ref{lem:eta} the function $g(x)^{-1}$ has divisor $6(O)-\sum_{R'\in E[\eta]\smallsetminus O}(R')$. As $[-2]$ permutes $E[\eta]$, the functions $Q\mapsto\prod_{R\in E[2]}g(x(Q+R))^{-1}$ and $Q\mapsto g(x([-2]Q))^{-1}$ have the same divisor, so their ratio is a constant $\beta_0$. In the parameter $t$ of $\widehat E$ one has $g(x)^{-1}=t^6(1+O(t))$ and $[-2]t=-2t+O(t^2)$; comparing leading terms at $O$ gives $\beta_0=2^{-6}\prod_{R\in E[2]\smallsetminus O}g(x(R))^{-1}$. The nonzero $2$-torsion points have $2y+1=0$ and $x^3=27/4$, so $g(x(R))=81(5+4\zeta_3)/28$ and $\beta_0=\beta^{-3}$. Hence $\prod_R\Upsilon(Q+R)=\beta^4\beta_0\,g(x([-2]Q))^{-1}=\Upsilon([-2]Q)$.

As $P_0$ and $O$ have distinct reductions, $x(P_0+X)\in\OO[[X]]$ with constant term $3$, and $g(3)=81(3+\zeta_3)/7\in\OO^\times$; so $f_\eta\in\OO[[X]]^\times$. The conjugates of $v_{n+1}$ over $\Phi_n$ are the points $v_{n+1}+R$ with $R\in\widehat E[\varpi]=E[2]$, and $P_0\in E(\Q)$; so the first assertion, applied to $Q=P_0+v_{n+1}$, gives $N_{\Phi_{n+1}/\Phi_n}(u_{\eta,n+1})=\Upsilon([-2](P_0+v_{n+1}))=u_{\eta,n}$, since $[-2]P_0=P_0$. The same computation with a formal variable is the Coleman norm identity for $f_\eta$.
\end{proof}

The residues of the $u_{\eta,n}$ all equal a fixed $\bar u\in\F_4^\times$; dividing by its Teichm\"uller lift gives $u'_\eta\in\varprojlim_nU_n$, whose Coleman series differs from $f_\eta$ by a constant. Let $\xi_\eta\in U^*_\infty$ be the class of $u'_\eta\otimes1\otimes v^{\otimes-1}$, and use the same letter for its image in $V^*_\infty$. Then
\begin{equation}\label{eq:bridge}
\delta(\xi_\eta)=(D\log\Upsilon)(P_0),\qquad \delta_n(u'_\eta\otimes1\otimes v^{\otimes-1})=(D\log\Upsilon)(P_0+v_n),
\end{equation}
where $D\log\Upsilon=-(2y+1)\,g'(x)/g(x)$.

\begin{proposition}\label{prop:exact}
$\delta(\xi_\eta)=-(7-\eta)=-3\zeta_3^2\eta$, a unit of $\OO$, and $\delta_{\mathbf1}(\xi_\eta)=-\tfrac32(7-\eta)$.
\end{proposition}

\begin{proof}
At $P_0=(3,4)$ one has $2y+1=9$, $g'(3)=27$ and $g(3)=81(3+\zeta_3)/7$, so \eqref{eq:bridge} gives $\delta(\xi_\eta)=-21/(3+\zeta_3)=-3(2-\zeta_3)=-(7-\eta)$, using $(3+\zeta_3)(3+\zeta_3^2)=7$. Moreover $7-\eta=\eta(\bar\eta-1)=3\zeta_3^2\eta$ has norm $63$. The last value is \eqref{eq:delta1}.
\end{proof}

\medskip

It remains to show that $\xi_\eta$ belongs to $V^{*,+}_\infty$. The twisted sums that define $\delta_\chi$ are character sums of Kronecker--Eisenstein series over global torsion points, and their identification with Hecke $L$-values is the archimedean theorem of Damerell, in the form given by Goldstein and Schappacher.

For a lattice $\mathfrak L\subset\C$ and $z\in\C\smallsetminus\mathfrak L$, let $\mathcal E^*_1(z,\mathfrak L)$ be the value at $s=0$ of the analytic continuation of
\[
\sum_{w\in\mathfrak L}\frac{1}{(z+w)\,|z+w|^{2s}},
\]
which converges for $\mathrm{Re}(s)>1/2$. Let $\mathrm{vol}(\mathfrak L)>0$ be the covolume of $\mathfrak L$. The function $\mathcal E^*_1(\,\cdot\,,\mathfrak L)$ is odd and $\mathfrak L$-periodic, $\mathcal E^*_1(\lambda z,\lambda\mathfrak L)=\lambda^{-1}\mathcal E^*_1(z,\mathfrak L)$ for $\lambda\in\C^\times$, and \cite[\S1]{GS}, \cite{We}
\[
\frac{\partial}{\partial\bar z}\,\mathcal E^*_1(z,\mathfrak L)=-\frac{\pi}{\mathrm{vol}(\mathfrak L)},
\]
its only singularities being simple poles of residue $1$ at the points of $\mathfrak L$.

\begin{lemma}\label{lem:locglob}
For $n\ge0$ the field $K(E[2^{n+2}])$ has a single prime above $\mathfrak p$, with completion $\Phi_n$, and $\Gal(K(E[2^{n+2}])/K)\simeq\Gal(\Phi_n/\Phi)\simeq(\OO/2^{n+2}\OO)^\times$ through $\kappa$. It is the ray class field of $K$ of conductor $3\cdot2^{n+2}$. For an anticyclotomic character $\chi$ factoring through $\Gal(\Phi_n/\Phi)$, the number $\varpi^{n+2}\delta_\chi(\xi_\eta)$ is algebraic and equals
\[
\sum_{\gamma}\chi(\gamma)\,(D\log\Upsilon)\bigl(P_0+[\kappa(\gamma)]v_n\bigr),
\]
the sum running over $\Gal(K(E[2^{n+2}])/K)$.
\end{lemma}

\begin{proof}
The Galois group embeds into $\mathrm{Aut}_{\OO_K}(E[2^{n+2}])=(\OO_K/2^{n+2})^\times$, and the decomposition group at a prime above $\mathfrak p$ is $\Gal(\Phi_n/\Phi)$, of the same order, by Lemma~\ref{lem:curve}(i). The field lies in the ray class field of conductor $3\cdot2^{n+2}$, as $\sigma_{(\beta)}$ acts on $E[2^{n+2}]$ as $[\beta]$, which is trivial for $\beta\equiv1\pmod{3\cdot2^{n+2}}$; the degree of that field, $\#(\OO_K/3\cdot2^{n+2})^\times/\#\OO_K^\times$, equals $\#(\OO_K/2^{n+2})^\times$, so the two coincide.

 As $\Upsilon$ has coefficients in $K$ and $P_0\in E(\Q)$, the element $\gamma$ acts on $(D\log\Upsilon)(P_0+v_n)$ through $v_n$, and \eqref{eq:bridge} gives the formula.
\end{proof}

\begin{proposition}\label{prop:eisen}
For $z\notin\eta^{-1}\Lambda_E$,
\[
(D\log\Upsilon)\bigl(\iota(z)\bigr)=7\,\mathcal E^*_1(z,\Lambda_E)-\mathcal E^*_1(z,\eta^{-1}\Lambda_E).
\]
\end{proposition}

\begin{proof}
As $\Lambda_E\subseteq\eta^{-1}\Lambda_E$ and $\mathrm{vol}(\eta^{-1}\Lambda_E)=\mathrm{vol}(\Lambda_E)/7$, the right-hand side is $\Lambda_E$-periodic, odd and meromorphic, with residue $6$ at the points of $\Lambda_E$ and $-1$ at the other points of $\eta^{-1}\Lambda_E$. By Lemma~\ref{lem:eta}, $\Upsilon$ has divisor $6(O)-\sum_{R'\in E[\eta]\smallsetminus O}(R')$, so $(D\log\Upsilon)\circ\iota=\frac{d}{dz}\log(\Upsilon\circ\iota)$ has the same poles and residues; it is odd, as $\Upsilon\circ\iota=\beta/g(\wp)$ is even. The difference of the two functions is a holomorphic elliptic function, hence constant, and an odd constant is zero.
\end{proof}

\begin{proposition}[Explicit interpolation]\label{prop:interp}
Let $\chi$ be a finite anticyclotomic character, regarded as a ray class character of $K$ through Lemma~\ref{lem:locglob} and the Artin map, and let $L_{(2)}$ denote the $L$-function with its Euler factor at $\mathfrak p$ removed. Then
\[
\delta_\chi(\xi_\eta)=-3\bigl(7-\eta\,\chi(\eta)^{-1}\bigr)\frac{L_{(2)}(\overline\phi\chi,1)}{\Omega_E},
\]
where $\chi(\eta)=\chi(\sigma_{(\eta)})$; in particular the quotient $L_{(2)}(\overline\phi\chi,1)/\Omega_E$ is algebraic. The factor $7-\eta\chi(\eta)^{-1}$ is nonzero and a $2$-adic unit.
\end{proposition}

\begin{proof}
Let $\chi$ factor through $\Gal(\Phi_n/\Phi)$, put $d=2^{n+2}$ and $\mathfrak g=3d\OO_K$, and write $\Omega=\Omega_E$. Put $w_0=2\Omega/3$ and $t_n=\Omega/\varpi^{n+2}$, so that $\iota(w_0)=P_0$ and $\iota(t_n)=v_n$, and for a lattice $\mathfrak L$ put
\[
S(\chi,\mathfrak L)=\sum_\gamma\chi(\gamma)\,\mathcal E^*_1\bigl(w_0+\kappa(\gamma)t_n,\mathfrak L\bigr),
\]
the sum over $\Gal(K(E[d])/K)$, where $\kappa(\gamma)t_n$ means $\alpha t_n$ for any $\alpha\in\OO_K$ congruent to $\kappa(\gamma)$ modulo $d$. By Lemma~\ref{lem:locglob} and Proposition~\ref{prop:eisen}, $\varpi^{n+2}\delta_\chi(\xi_\eta)=7S(\chi,\Lambda_E)-S(\chi,\eta^{-1}\Lambda_E)$.

The two sums are proportional. By homogeneity $\mathcal E^*_1(z,\eta^{-1}\Lambda_E)=\eta\,\mathcal E^*_1(\eta z,\Lambda_E)$. As $\eta\equiv1\pmod3$, one has $\eta w_0\equiv w_0$ modulo $\Lambda_E$, and $\eta\kappa(\gamma)t_n\equiv\kappa(\sigma_{(\eta)}\gamma)t_n$, since $\sigma_{(\eta)}$ acts on $E[d]$ as $[\eta]$. Reindexing the sum gives $S(\chi,\eta^{-1}\Lambda_E)=\eta\chi(\eta)^{-1}S(\chi,\Lambda_E)$, and so
\[
\varpi^{n+2}\delta_\chi(\xi_\eta)=\bigl(7-\eta\chi(\eta)^{-1}\bigr)S(\chi,\Lambda_E).
\]

To evaluate $S(\chi,\Lambda_E)$, observe that every ideal $\mathfrak b$ prime to $\mathfrak g$ has a unique generator $\beta_\mathfrak b\equiv1\pmod3$, as $\OO_K^\times\to(\OO_K/3)^\times$ is bijective, and that $\phi(\mathfrak b)=\beta_\mathfrak b$. As $\mathfrak b$ runs over the ray classes modulo $\mathfrak g$, the symbol $\sigma_\mathfrak b$ runs over $\Gal(K(E[d])/K)$ and acts on $E[d]$ as $[\beta_\mathfrak b]$, and $w_0+\beta_\mathfrak bt_n\equiv\beta_\mathfrak b(w_0+t_n)$ modulo $\Lambda_E$, again because $\beta_\mathfrak b\equiv1\pmod3$.

Now $w_0+t_n=\tfrac{\Omega}{3d}\rho$ with $\rho=2d+3(-1)^n$, as $\varpi^{n+2}=(-1)^nd$, and $\rho\equiv(-1)^{n+1}\pmod3$. Put $u=(-1)^{n+1}$ and $\mathfrak r=(u\rho)$, an ideal prime to $\mathfrak g$ with distinguished generator $u\rho$.

For $\mathrm{Re}(s)>1/2$ let $\mathcal E_{1,s}(z)=\sum_{w\in\Lambda_E}(z+w)^{-1}|z+w|^{-2s}$, whose continuation to $s=0$ is $\mathcal E^*_1(z,\Lambda_E)$. For $z=w_0+\beta_\mathfrak bt_n$, translating by the lattice amounts to writing $z+w=\tfrac{\Omega}{3d}\alpha$ with $\alpha\equiv\beta_\mathfrak b\rho\pmod{\mathfrak g}$. The integral ideals $\mathfrak a=(\alpha)$ then run once through the ray class $[\mathfrak b\mathfrak r]$. Indeed, $u\alpha\equiv1\pmod3$ is the distinguished generator of $\mathfrak a$, and
\[
u\alpha\equiv\beta_\mathfrak b(u\rho)\pmod{\mathfrak g}.
\]
Conversely, the distinguished generator of every integral ideal in that ray class satisfies this congruence. In particular $\phi(\mathfrak a)=u\alpha$, and
\[
(u\alpha)^{-1}|u\alpha|^{-2s}
=\frac{\overline\phi(\mathfrak a)}{(N\mathfrak a)^{1+s}}.
\]
Pulling $\Omega/(3d)$ out of the series gives
\[
\mathcal E_{1,s}(w_0+\beta_\mathfrak bt_n)=\frac{3du}{\Omega}\Bigl|\frac{\Omega}{3d}\Bigr|^{-2s}\sum_{\mathfrak a\in[\mathfrak b\mathfrak r]}\frac{\overline\phi(\mathfrak a)}{N\mathfrak a^{1+s}},
\]
the sum running over the integral ideals in the ray class of $\mathfrak b\mathfrak r$ modulo $\mathfrak g$.

Finally sum over the ray classes $[\mathfrak b]$, with weight $\chi(\mathfrak b)=\chi(\sigma_\mathfrak b)$. For $\mathfrak a\in[\mathfrak b\mathfrak r]$ this weight is $\chi(\mathfrak a)\chi(\mathfrak r)^{-1}$. Consequently the partial series combine into $L_\mathfrak g(\overline\phi\chi,1+s)$, with the Euler factors at the primes dividing $\mathfrak g$ removed. Continuing analytically and setting $s=0$ gives
\[
S(\chi,\Lambda_E)=\frac{3du}{\Omega}\,\chi(\mathfrak r)^{-1}L_\mathfrak g(\overline\phi\chi,1).
\]
As $\overline\phi$ is ramified at $\sqrt{-3}$ and $\chi$ is unramified there, $L_\mathfrak g=L_{(2)}$. Also $u\rho\equiv-3\pmod d$, so $\sigma_\mathfrak r$ acts on $E[d]$ as $[-3]$. Since $-3=(\sqrt{-3})^2$ lies in $G^+$, on which $\chi$ is trivial, $\chi(\mathfrak r)=1$. Finally
\[
3du=3d(-1)^{n+1}=-3\varpi^{n+2},
\]
which gives the formula.

Under the embedding into $\C$ one has $|\eta\chi(\eta)^{-1}|=\sqrt7$, so the factor is nonzero. As $\chi(\eta)$ is a root of unity of $2$-power order, $7-\eta\chi(\eta)^{-1}\equiv7-\eta$ modulo the maximal ideal of $\overline\Z_2$, and $7-\eta$ is a unit by Proposition~\ref{prop:exact}.
\end{proof}

For $\chi\ne\mathbf1$ the character $\overline\phi\chi$ is ramified at $\mathfrak p$, so $L_{(2)}(\overline\phi\chi,1)=L(\overline\phi\chi,1)$. For $\chi=\mathbf1$, removing the Euler factor at $\mathfrak p$ multiplies the central value by $1-\overline\phi(\mathfrak p)/4=\tfrac32$, as $\phi(\mathfrak p)=-2$, and with $L(E,1)/\Omega_E=1/3$ the formula returns $\delta_{\mathbf1}(\xi_\eta)=-\tfrac32(7-\eta)$, in agreement with Proposition~\ref{prop:exact}. Proposition~\ref{prop:interp} is an explicit form of Damerell's theorem \cite{Dam} for $E$.

\begin{corollary}\label{cor:plus}
$\delta_\chi(\xi_\eta)=0$ for every $\chi\in\Xi^-$; that is, $\xi_\eta\in V^{*,+}_\infty$.
\end{corollary}

\begin{proof}
Let $\chi\in\Xi^-$. It is nontrivial, of exact order $2^n$ with $n$ odd by Lemma~\ref{lem:cond}. As $\overline\phi\chi$ is the composite of $\phi\chi^{-1}$ with the nontrivial automorphism of $K$, $L(\overline\phi\chi,1)=L(\phi\chi^{-1},1)$, and $W(\phi\chi^{-1})=(-1)^nW(\phi)=-1$ by Proposition~\ref{prop:rn} and Lemma~\ref{lem:curve}(iv). Hence $L(\overline\phi\chi,1)=0$, and Proposition~\ref{prop:interp} gives $\delta_\chi(\xi_\eta)=0$.
\end{proof}

\section{Heegner points}\label{sec:minus}

Let $K'=\Q(\sqrt{-11})$. Among the imaginary quadratic fields of class number one it is the only one in which $3$ splits and $2$ is inert; thus $K'$ satisfies the Heegner hypothesis for $N=27$, its completion at $\mathfrak p'=2\OO_{K'}$ is $K'_{\mathfrak p'}=\Phi$, and $\OO_{K'}^\times=\{\pm1\}$.

 Let $f$ be the newform of level $27$ attached to $E$. As $E$ has modular degree $1$ and Manin constant $1$ \cite{LMFDB}, there is an isomorphism $\theta\colon X_0(27)\to E$ with $\theta(\infty)=O$ and $\theta^*\omega_E=2\pi i f(z)\,dz$, the sign being fixed by composing with $[-1]$ if necessary. Let $\mathfrak n=27\OO_{K'}+\tfrac{-23+\sqrt{-11}}{2}\OO_{K'}$, an ideal with $\OO_{K'}/\mathfrak n\simeq\Z/27\Z$, let $\OO_c$ be the order of conductor $c$ and $K'[c]$ its ring class field, and for $n\ge-1$ let
\[
y_n=\theta\bigl(\C/\OO_c\to\C/(\mathfrak n\cap\OO_c)^{-1}\bigr)\in E(K'[c]),\qquad c=2^{n+1},
\]
be the Heegner point of conductor $2^{n+1}$ attached to $\mathfrak n$; thus $y_{-1}=y_{K'}\in E(K')$. As $2$ is inert in $K'$, the norm relations \cite[Prop.~3.10]{Dar} read
\[
\Tr_{K'[2]/K'}\,y_0=a_2(E)\,y_{K'},\qquad\Tr_{K'[2^{n+2}]/K'[2^{n+1}]}\,y_{n+1}=a_2(E)\,y_n-y_{n-1}\quad(n\ge0);
\]
the first relation carries no correction term because there is no ideal of norm $2$, so all three cyclic $2$-isogenies from a curve with CM by $\OO_{K'}$ raise the conductor. As $a_2(E)=0$, they become
\begin{equation}\label{eq:heeg}
\Tr_{K'[2]/K'}\,y_0=0,\qquad\Tr_{K'[2^{n+2}]/K'[2^{n+1}]}\,y_{n+1}=-\,y_{n-1}\quad(n\ge0).
\end{equation}
This is where supersingularity enters, and it is what produces the alternating behaviour below.

\begin{lemma}\label{lem:levels}
Let $K'_n$ be the $n$-th layer of the anticyclotomic $\Z_2$-extension of $K'$. For $m\ge1$ the prime $\mathfrak p'$ is totally ramified in $K'[2^m]/K'$ and $[K'[2^m]:K']=3\cdot2^{m-1}$; for $m\ge2$ one has $K'[2^m]\cap K'_\infty=K'_{m-2}$. In particular $K'_n\subseteq K'[2^{n+2}]$ with $[K'[2^{n+2}]:K'_n]=6$, and $K'_n\not\subseteq K'[2^{n+1}]$ for $n\ge1$; the completion of $K'_n$ at $\mathfrak p'$ is $\Psi_n$.
\end{lemma}

\begin{proof}
As $h_{K'}=1$ and $\OO_{K'}^\times\subseteq\Z_2^\times$, class field theory identifies $\Gal(K'[2^m]/K')$ with $\OO^\times/\Z_2^\times(1+2^m\OO)$ through the local reciprocity map at $\mathfrak p'$, a group of order $\#(\OO/2^m)^\times/\#(\Z/2^m)^\times=3\cdot2^{m-1}$; in particular $\mathfrak p'$ is totally ramified. The image of $\Z_2^\times$ in $G$ is $\Fr$-fixed, hence lies in $G^+$ and has trivial image in $G^-$. By Lemma~\ref{lem:global}, the common quotient giving $K'[2^m]\cap K'_\infty$ is therefore $G^-$ modulo the image of $1+2^m\OO$. Lemma~\ref{lem:split} identifies it with $G^-/2^{m-2}G^-$, proving that the intersection is $K'_{m-2}$. Taking $m=n+2$ gives the degree $6$, while $m=n+1$ gives $K'[2^{n+1}]\cap K'_\infty=K'_{n-1}$ for $n\ge1$. The assertion about completions follows from Lemma~\ref{lem:global}.
\end{proof}

By Lemmas~\ref{lem:curve}(ii) and~\ref{lem:levels}, $E(\Psi_n)\otimes\Z_2=\cF(\m_{\Psi_n})$. Since $\mathfrak p'$ is totally ramified in $K'[2^{n+2}]/K'$, localisation at $\mathfrak p'$ commutes with traces, and we put
\begin{equation}\label{eq:zn}
z_n=\tfrac13\,\mathrm{loc}_{\mathfrak p'}\bigl(\Tr_{K'[2^{n+2}]/K'_n}\,y_{n+1}\bigr)\ \in\ \cF(\m_{\Psi_n})\qquad(n\ge0),
\end{equation}
the trace being over a group of order $6$; division by $3$ is harmless in the $\Z_2$-module $\cF(\m_{\Psi_n})$.

\begin{proposition}\label{prop:heegsign}
One has $z_0=-\mathrm{loc}_{\mathfrak p'}(y_{K'})$, $\Tr^\cF_{\Psi_1/\Phi}\,z_1=0$, and $\Tr^\cF_{\Psi_n/\Psi_{n-1}}\,z_n=-z_{n-2}$ for $n\ge2$. Consequently $z_n\in A^-$ for $n$ even and $z_n\in A^+$ for $n$ odd, and $\Tr^\cF_{\Psi_n/\Phi}z_n=\pm[2^{n/2}]_\cF\,z_0$ for $n$ even.
\end{proposition}

\begin{proof}
By \eqref{eq:heeg}, $\Tr_{K'[4]/K'}y_1=\Tr_{K'[2]/K'}(-y_{K'})=-3y_{K'}$, as $[K'[2]:K']=3$; this gives $z_0$. Next $\Tr_{K'[8]/K'}y_2=\Tr_{K'[4]/K'}(-y_0)=-2\Tr_{K'[2]/K'}y_0=0$, so $\Tr^\cF_{\Psi_1/\Phi}z_1=0$.

For $n\ge2$, transitivity and \eqref{eq:heeg} give
\[
\Tr^\cF_{\Psi_n/\Psi_{n-1}}z_n
=-\tfrac13\,\mathrm{loc}_{\mathfrak p'}
\bigl(\Tr_{K'[2^{n+1}]/K'_{n-1}}y_{n-1}\bigr).
\]
By Lemma~\ref{lem:levels}, $K'_{n-1}\cap K'[2^n]=K'_{n-2}$ and $K'_{n-1}K'[2^n]=K'[2^{n+1}]$, so restriction identifies
\[
\Gal(K'[2^{n+1}]/K'_{n-1})\simeq\Gal(K'[2^n]/K'_{n-2}).
\]
As $y_{n-1}$ is defined over $K'[2^n]$, the last trace is $\Tr_{K'[2^n]/K'_{n-2}}y_{n-1}=3z_{n-2}$ after localisation.

Since the trace from $\Psi_{s+1}$ to $\Psi_s$ of a point of $\cF(\m_{\Psi_s})$ is multiplication by $2$, the relation $\Tr^\cF_{\Psi_n/\Psi_{n-1}}z_n=-z_{n-2}$ gives by induction
\[
\Tr^\cF_{\Psi_n/\Psi_{n-2k-1}}\,z_n=(-1)^{k+1}[2^k]_\cF\,z_{n-2k-2}\ \in\ \cF(\m_{\Psi_{n-2k-2}})\qquad\bigl(0\le k\le\tfrac{n-2}{2}\bigr),
\]
and the indices $r=n-2k-1$ are the $r$ with $1\le r\le n$ and $r\not\equiv n\pmod2$. For $n$ even, Lemma~\ref{lem:trace} therefore gives $z_n\in A^-$ when $n\ge2$, Lemma~\ref{lem:base} gives $z_0\in A^-$, and the case $k=(n-2)/2$ followed by the trace from $\Psi_1$ to $\Phi$ gives the last assertion. For $n$ odd, the conditions of Lemma~\ref{lem:trace} hold at every even $r\ge2$, and at $r=0$ one has $\Tr^\cF_{\Psi_n/\Phi}z_n=\pm[2^{(n-1)/2}]_\cF\Tr^\cF_{\Psi_1/\Phi}z_1=0$; so $z_n\in A^+$.
\end{proof}

\medskip

It remains to show that $z_0$ generates $\cF(\m_\Phi)$. To this end, we identify the bottom Heegner point explicitly.

\begin{theorem}\label{thm:index}
Embed $K'$ in $\C$ by $\sqrt{-11}\mapsto i\sqrt{11}$, and let $\vartheta=(-23+\sqrt{-11})/54$, a root of the Heegner form $27X^2+23X+5$. Then
\[
y_{K'}=\theta(\vartheta)=Y,\qquad Y=\Bigl(\frac{1-\sqrt{-11}}{2},\,-1-\sqrt{-11}\Bigr).
\]
The point $Y$ is not divisible by $2$ in $E(\Phi)$ for either embedding of $K'$ into $\Phi$, and $z_0$ generates the $\OO$-module $\cF(\m_\Phi)$.
\end{theorem}

\begin{proof}
With $x=(1-\sqrt{-11})/2$ and $y=-1-\sqrt{-11}$ one has $x^3-7=-11+\sqrt{-11}=y^2+y$, so $Y\in E(K')$. Put $P_H=\theta(\vartheta)$. As $\Z+\Z\vartheta=27^{-1}\mathfrak n$ and $h_{K'}=1$, one has $P_H=y_{K'}\in E(K')$.

The normalisation of $\theta^*\omega_E$ gives $\iota^{-1}(P_H)=z_H$ modulo $\Lambda_E$, where
\[
z_H=\sum_{n\ge1}\frac{a_n(f)}{n}\,e^{2\pi in\vartheta},\qquad f=q\prod_{m\ge1}(1-q^{3m})^2(1-q^{9m})^2,
\]
the product being the unique normalised cusp form of weight $2$ on $\Gamma_0(27)$. As $|a_n(f)|\le d(n)\sqrt n\le2n$ and $\rho=|e^{2\pi i\vartheta}|=e^{-\pi\sqrt{11}/27}<0.68$,
\[
\left|z_H-\sum_{n=1}^{M}\frac{a_n(f)}{n}e^{2\pi in\vartheta}\right|
\le\frac{2\rho^{M+1}}{1-\rho}<10^{-19}\qquad(M=120).
\]
The coordinates of $P_H$ are $x(P_H)=\wp(z_H)$ and $2y(P_H)+1=\wp'(z_H)$ for the lattice $\Lambda_E=\Omega_E\OO_K$. The ball-arithmetic computation \cite{Jo} in the appendix includes this tail in the enclosure for $z_H$ before evaluating $\wp$ and $\wp'$. It gives
\[
|x(P_H)-x(Y)|<10^{-15},\qquad|y(P_H)-y(Y)|<10^{-15}.
\]

Suppose that $P_H\ne Y$. Since $|2y(Y)+1|=\sqrt{45}$, the second inequality excludes $P_H=-Y$, so $x(P_H)\ne x(Y)$, and $Q=P_H-Y$ satisfies
\[
x(Q)=\Bigl(\frac{y(P_H)+y(Y)+1}{x(P_H)-x(Y)}\Bigr)^2-x(P_H)-x(Y).
\]
As $|y(P_H)+y(Y)+1|>6$ and $|x(P_H)+x(Y)|<5$, one has $|x(Q)|>10^{31}$ at the complex place of $K'$. This place has local degree $2=[K':\Q]$, so the absolute logarithmic height satisfies $h(x(Q))>31\log10$. Silverman's bound \cite[Thm.~1.1]{Sil}, in which $j(E)=b_2(E)=0$ and $h(\Delta_E)=9\log3$, gives
\[
\hat h(P)-\tfrac12h(x(P))\in\bigl[-\tfrac34\log3-0.973,\ \tfrac34\log3+1.07\bigr]
\]
for every algebraic point $P$, with $\hat h$ normalised as there; so $\hat h(Q)>33$.

 On the other hand $\hat h(Q)\le2\hat h(P_H)+2\hat h(Y)$. The coordinate $x(Y)$ is an algebraic integer of absolute value $\sqrt3$, so $h(x(Y))=\log\sqrt3$ and $\hat h(Y)<3$.

It remains to bound $\hat h(P_H)$. The Gross--Zagier formula \cite[Thm.~V.2.1]{GZ}, with Manin constant $1$ and $\#\OO_{K'}^\times/2=1$, reads
\[
L'(E/K',1)=\frac{\|\omega_E\|^2}{\sqrt{11}}\,\hat h_{K'}(P_H),
\qquad
\|\omega_E\|^2=\int_{E(\C)}|\omega_E\wedge\overline{\omega_E}|
=\sqrt3\,\Omega_E^2.
\]
The last equality is twice the area of $\C/\Lambda_E$. Here $\hat h_{K'}=4\hat h$ is the N\'eron--Tate height relative to $K'$: one factor of $2$ comes from $[K':\Q]$, and the other from the factor between the bilinear N\'eron--Tate height and the normalisation of \cite{Sil}. As $L'(E/K',1)=L(E,1)L'(E^{(-11)},1)$ with $L(E,1)=\Omega_E/3$,
\[
\hat h(P_H)=\frac{\sqrt{11}\,L'(E^{(-11)},1)}{12\sqrt3\,\Omega_E}.
\]
The twist $E^{(-11)}$ has conductor $3267$ and root number $-1$. Writing $b_n$ for its Fourier coefficients and $\alpha=2\pi/\sqrt{3267}$, we have \cite{Cre}
\[
L'(E^{(-11)},1)=2\sum_{n\ge1}\frac{b_n}{n}E_1(\alpha n),
\qquad E_1(t)=\int_t^\infty\frac{e^{-u}}u\,du.
\]
Using $|b_n|\le2n$ and $E_1(t)\le e^{-t}/t$ gives
\[
L'(E^{(-11)},1)\le\frac4\alpha\sum_{n\ge1}\frac{e^{-\alpha n}}n
=-\frac4\alpha\log(1-e^{-\alpha})<83.
\]
Hence $\hat h(P_H)<8$ as $\Omega_E>1.76$. Thus $\hat h(Q)<22$, contradicting $\hat h(Q)>33$, and $P_H=Y$.

For the second assertion, multiplication by $3$ sends the reduction of $Y$ to zero by Lemma~\ref{lem:curve}(ii). The addition law gives
\[
[3]Y=\Bigl(\frac{37}{36},\,-\frac12+\frac{155}{216}\sqrt{-11}\Bigr),\qquad t([3]Y)=-\frac{x([3]Y)}{y([3]Y)}=\frac{222}{108-155\sqrt{-11}},
\]
and $108-155\sqrt{-11}$ has odd norm, so $\mathrm{ord}(t([3]Y))=1$ under either embedding $K'\to\Phi$.

 Hence $[3]Y\in\widehat E(\m_\Phi)\smallsetminus\widehat E(\m_\Phi^2)$, and $\widehat E(\m_\Phi^2)=[2]\widehat E(\m_\Phi)$. If $Y=2R$ with $R\in E(\Phi)$, then $2[3]R$ reduces to zero, so $[3]R$ does, $\overline E(\F_4)$ having odd order; then $[3]Y=[2][3]R\in[2]\widehat E(\m_\Phi)$, a contradiction. As $E(\Phi)\otimes\Z_2=\cF(\m_\Phi)$ is free of rank one over $\OO$, the image of $y_{K'}$ generates it, and so does $z_0=-\mathrm{loc}_{\mathfrak p'}(y_{K'})$ by Proposition~\ref{prop:heegsign}.
\end{proof}

\section{Proof of Rubin's conjecture}\label{sec:criterion}

It remains to verify the hypothesis \eqref{eq:bottom} of Proposition~\ref{prop:crit}. A Herbrand quotient computation reduces it to a trace bound, which the Heegner system supplies.

For a finitely generated $\Z_2[\Gamma_n]$-module $Z$ put $h(Z)=|\Hh^0(\Gamma_n,Z)|/|H^1(\Gamma_n,Z)|$. It is multiplicative in short exact sequences and equals $1$ on finite modules, so $h(Z)$ depends only on the $\Q_2[\Gamma_n]$-module $Z\otimes\Q$. Indeed, two lattices in the same rational representation have the same quotient, since their intersection has finite index in each. For a rational representation below we write $h$ for the common value on its lattices.

\begin{lemma}\label{lem:herbrand}
For even $n\ge2$ one has $h(A^-_n)=2^n$.
\end{lemma}

\begin{proof}
By Lemma~\ref{lem:tors} and the normal basis theorem, $\lambda$ identifies $\cF(\m_{\Psi_n})\otimes_\OO\Phi$ with $\Psi_n\simeq\Phi[\Gamma_n]$. Let $\mathcal W_k$ be the sum of the isotypic components of $\Phi[\Gamma_n]$ for the characters of exact order $2^k$. As $\lambda_\chi(y)$ is, up to a nonzero scalar, the component of $\lambda(y)$ at $\chi$, Lemma~\ref{lem:cond} gives $A^-_n\otimes\Phi=\bigoplus_{k\ {\rm even}}\mathcal W_k$.

 For $0\le r\le n$, Shapiro's lemma applied to $\Gal(\Psi_n/\Psi_r)$, of order $2^{n-r}$, gives $\Hh^0(\Gamma_n,\OO[\Gamma_r])=\OO/2^{n-r}\OO$ and $H^1(\Gamma_n,\OO[\Gamma_r])=0$, so that $h(\OO[\Gamma_r])=4^{n-r}$. As $\Phi[\Gamma_r]=\bigoplus_{k\le r}\mathcal W_k$, this gives $h(\mathcal W_0)=4^n$ and $h(\mathcal W_k)=4^{-1}$ for $1\le k\le n$, and the product over even $k$ is $4^{n/2}=2^n$.
\end{proof}

The Herbrand computation depends only on the rational representation. What changes at $p=2$ is the parity: the useful layers are the even ones, because a nontrivial character of exact order $2^k$ has conductor exponent $k+2$ rather than $k+1$ (Lemma~\ref{lem:cond}). The Heegner points fall on the matching side by Proposition~\ref{prop:heegsign}, so the alternation of the norm relations and the shift in the conductor agree.

\begin{proposition}\label{prop:h1van}
$H^1(G^-,A^-)=0$; equivalently, \eqref{eq:bottom} holds.
\end{proposition}

\begin{proof}
Let $n\ge2$ be even. By Lemma~\ref{lem:base}, $(A^-_n)^{\Gamma_n}=\cF(\m_\Phi)$, so
\[
\Hh^0(\Gamma_n,A^-_n)=\cF(\m_\Phi)\big/\Tr^\cF_{\Psi_n/\Phi}A^-_n.
\]
By Proposition~\ref{prop:heegsign}, $z_n\in A^-_n$ and $\Tr^\cF_{\Psi_n/\Phi}z_n=\pm[2^{n/2}]_\cF z_0$. As $z_0$ generates the rank-one $\OO$-module $\cF(\m_\Phi)$ by Theorem~\ref{thm:index}, the image of the $\OO$-linear trace contains $[2^{n/2}]_\cF\cF(\m_\Phi)$, of index $\#(\OO/2^{n/2}\OO)=2^n$.

Comparing this bound with Lemma~\ref{lem:herbrand} gives
\[
|\Hh^0(\Gamma_n,A^-_n)|\le2^n=h(A^-_n)
=\frac{|\Hh^0(\Gamma_n,A^-_n)|}{|H^1(\Gamma_n,A^-_n)|}.
\]
Consequently $H^1(\Gamma_n,A^-_n)=0$ at every even layer.

 As $A^-=\bigcup_nA^-_n$ with $(A^-)^{\Gal(\Psi_\infty/\Psi_n)}=A^-_n$, and the even $n$ are cofinal, $H^1(G^-,A^-)=\varinjlim_{n\ \mathrm{even}}H^1(\Gamma_n,A^-_n)=0$.

For the equivalence, the cohomology of $0\to A^-\to A^-\otimes\Phi\to A^-\otimes\Phi/\OO\to0$ gives an exact sequence
\[
(A^-)^{G^-}\otimes\Phi\longrightarrow\bigl(A^-\otimes\Phi/\OO\bigr)^{G^-}\longrightarrow H^1(G^-,A^-)\longrightarrow H^1(G^-,A^-\otimes\Phi),
\]
in which the last group vanishes, being at each finite level a $\Phi$-vector space killed by the order of the group, and $(A^-)^{G^-}=\cF(\m_\Phi)$.
\end{proof}

\begin{theorem}\label{thm:main}
Conjecture~\ref{conj} holds:
\[
V^*_\infty=V^{*,+}_\infty\oplus V^{*,-}_\infty,
\]
with $V^{*,+}_\infty=\Lambda\,\xi_\eta$ and $V^{*,-}_\infty$ both free of rank one over $\Lambda$.
\end{theorem}

\begin{proof}
By Proposition~\ref{prop:exact} and Corollary~\ref{cor:plus}, $\xi_\eta\in V^{*,+}_\infty$ and $\delta(\xi_\eta)\in\OO^\times$, and \eqref{eq:bottom} holds by Proposition~\ref{prop:h1van}. Proposition~\ref{prop:crit} gives the theorem.
\end{proof}

\section{Applications}\label{sec:app}

The first statement below is local; the others concern the curve $E$ and its field of complex multiplication $K=\Q(\sqrt{-3})$.

\begin{corollary}\label{cor:decomp}
$\cF(\m_{\Psi_\infty})=A^+\oplus A^-$, and $\cF(\m_{\Psi_n})=A^+_n\oplus A^-_n$ for every $n\ge0$.
\end{corollary}

\begin{proof}
By Proposition~\ref{prop:orth} and Theorem~\ref{thm:main}, the annihilator of $(A^+\otimes\Phi/\OO)\cap(A^-\otimes\Phi/\OO)$ is $V^{*,+}_\infty+V^{*,-}_\infty=V^*_\infty$, so the intersection is zero by perfectness.

Let $y\in\cF(\m_{\Psi_m})$. By the proof of Lemma~\ref{lem:AA}, $[2^m]_\cF\,y=y_++y_-$ with $y_\pm\in A^\pm_m$, and $y_+\otimes2^{-m}=-y_-\otimes2^{-m}$ in $\cF(\m_{\Psi_\infty})\otimes\Phi/\OO$, as $y\otimes1=0$. The two sides lie in $A^+\otimes\Phi/\OO$ and $A^-\otimes\Phi/\OO$ respectively, hence vanish, and as $A^\pm$ are saturated in $\cF(\m_{\Psi_\infty})$, $y_\pm=[2^m]_\cF\,a_\pm$ with $a_\pm\in A^\pm$. Here $a_\pm\in\cF(\m_{\Psi_m})$, as $\cF(\m_{\Psi_m})$ is saturated, and $y=a_++a_-$, as $\cF(\m_{\Psi_\infty})$ is torsion-free. Uniqueness follows from $A^+\cap A^-=0$ (Lemma~\ref{lem:AA}).
\end{proof}

Over $\Phi$ the decomposition is the Fourier decomposition of $\cF(\m_{\Psi_n})\otimes\Phi$; the content of Corollary~\ref{cor:decomp} is that it holds integrally, which rests on Theorem~\ref{thm:main}.

\medskip

We next turn to the non-vanishing of central $L$-values.

\begin{lemma}\label{lem:nonvan}
$\delta_\chi(\xi_\eta)\ne0$ for every $\chi\in\Xi^+$.
\end{lemma}

\begin{proof}
Let $\chi\in\Xi^+$ factor through $\Gamma_m$, and suppose that $\delta_\chi(\xi_\eta)=0$. Since $\delta_\chi(gx)=\chi(g)^{-1}\delta_\chi(x)$, the derivative vanishes on $\Lambda\xi_\eta=V^{*,+}_\infty$, and on $V^{*,-}_\infty$ by definition, hence on $V^*_\infty$ by Theorem~\ref{thm:main}.

 As $\lambda$ maps $\cF(\m_{\Psi_m})$ onto an open lattice in $\Psi_m$, there is $z\in\cF(\m_{\Psi_m})$ with $\lambda_\chi(z)\ne0$. Let $\OO_\chi\subset\overline\Z_2$ be the ring of integers of $\Phi_\chi=\Phi(\chi)$, put $y=\sum_{\gamma\in\Gamma_m}z^\gamma\otimes\chi^{-1}(\gamma)\in\cF(\m_{\Psi_m})\otimes_\OO\OO_\chi$, and extend \eqref{eq:pairing} $\OO_\chi$-linearly. The pairing remains perfect after the finite free base change $-\otimes_\OO\OO_\chi$. By \eqref{eq:fourier}, $\langle y\otimes\varpi^{-r},x\rangle=\varpi^{-r}\delta_\chi(x)\lambda_\chi(z)=0$ for every $x\in V^*_\infty$ and $r\ge1$, so $y\otimes\varpi^{-r}=0$ by perfectness. Thus $y$ is divisible by every power of $\varpi$ in $\cF(\m_{\Psi_\infty})\otimes\OO_\chi$, hence in $\cF(\m_{\Psi_m})\otimes\OO_\chi$, which is saturated in it by \S\ref{sec:kummer} and free of finite rank over $\OO$; so $y=0$. But the image of $\lambda(y)\in\Psi_m\otimes_\Phi\Phi_\chi$ in $\overline\Q_2$ is $\lambda_\chi(z)\ne0$.
\end{proof}

\begin{theorem}\label{thm:central}
Let $\chi$ be a character of $\Gamma_K$ of exact order $2^n$. Then $L(\phi\chi,1)\ne0$ if $n$ is even, and $L(\phi\chi,1)=0$ if $n$ is odd.
\end{theorem}

\begin{proof}
For $n$ odd, $W(\phi\chi)=-W(\phi)=-1$ by Proposition~\ref{prop:rn} and Lemma~\ref{lem:curve}(iv). For $n=0$, $L(\phi,1)=L(E,1)\ne0$.

Let $n\ge2$ be even, so that $\chi^{-1}\in\Xi^+$ by Lemma~\ref{lem:cond}. Lemma~\ref{lem:nonvan} gives $\delta_{\chi^{-1}}(\xi_\eta)\ne0$. In the interpolation formula of Proposition~\ref{prop:interp} the Euler factor at $\mathfrak p$ is absent because $\chi^{-1}$ is ramified there. Thus the formula reads
\[
\delta_{\chi^{-1}}(\xi_\eta)
=-3\bigl(7-\eta\chi(\eta)\bigr)
\frac{L(\overline\phi\chi^{-1},1)}{\Omega_E}.
\]
Its left-hand side is nonzero, giving $L(\overline\phi\chi^{-1},1)\ne0$, and $\overline\phi\chi^{-1}$ is the composite of $\phi\chi$ with the nontrivial automorphism of $K$.
\end{proof}

Rohrlich \cite{Roh} proved that in an anticyclotomic tower all but finitely many central values of sign $+1$ are nonzero. In the $2$-adic anticyclotomic tower of $K$, Theorem~\ref{thm:central} shows that none of them vanishes for $E$, including those at the lowest layers; the same holds for $L(\overline\phi\chi,1)=L(\phi\chi^{-1},1)$, and hence for the central value $L(\phi\chi,1)L(\overline\phi\chi,1)$ of the twist of $E/K$ by $\chi$.

\medskip

Finally, we study the minus signed Selmer group and deduce a bound for the growth of the Mordell--Weil rank. Let $K_n$ and $K_\infty$ be as in Lemma~\ref{lem:global} for $K=\Q(\sqrt{-3})$, and identify the completion of $K_n$ at the prime above $\mathfrak p$ with $\Psi_n$. For $0\le n\le\infty$, with $A^-_\infty=A^-$, define
\[
\Sel_-(K_n,E[2^\infty])=\ker\Bigl(H^1(K_n,E[2^\infty])\longrightarrow\frac{H^1(\Psi_n,E[2^\infty])}{\mathrm{Kum}_n(A^-_n\otimes\Phi/\OO)}\times\prod_{v\nmid\mathfrak p}H^1(K_{n,v},E[2^\infty])\Bigr),
\]
where $\mathrm{Kum}_n$ is the Kummer map, injective by Lemma~\ref{lem:tors}. Since $E(K_{n,v})\otimes\Q_2/\Z_2=0$ for $v\nmid\mathfrak p$, and $E(\Psi_n)\otimes\Q_2/\Z_2=\cF(\m_{\Psi_n})\otimes\Phi/\OO$ by Lemma~\ref{lem:curve}(ii), $\Sel_-(K_n,E[2^\infty])$ is the subgroup of the Selmer group $\Sel_{2^\infty}(E/K_n)$ cut out at $\mathfrak p$ by $A^-_n$.

\begin{theorem}\label{thm:sel}
$\Sel_-(K_\infty,E[2^\infty])=0$.
\end{theorem}

\begin{proof}
A nonzero point of $E[2]$ has $2y+1=0$ and $x^3=27/4$, so $\mathrm{ord}(x)=-2/3$; as $\Psi_n/\Q_2$ has ramification index $2^n$, one has $E(K_\infty)[2^\infty]=0$ and $E(\Psi_\infty)[2^\infty]=0$. By inflation--restriction, $H^1(K,E[2^\infty])\simeq H^1(K_\infty,E[2^\infty])^{\Gamma_K}$ and $H^1(\Phi,E[2^\infty])\simeq H^1(\Psi_\infty,E[2^\infty])^{\Gamma_K}$.

We first show that $\Sel_{2^\infty}(E/K)=0$. As $E(K)[2]=0$, it suffices to show that $\Sel_2(E/K)=0$. This is a vector space over $\OO_K/2=\F_4$ on which $\Gal(K/\Q)$ acts semilinearly, so it vanishes if its $\Gal(K/\Q)$-invariants do. Restriction identifies $H^1(\Q,E[2])$ with $H^1(K,E[2])^{\Gal(K/\Q)}$; let $b\in H^1(\Q,E[2])$ restrict into $\Sel_2(E/K)$. At primes $\ell\nmid6$ the class $b$ is unramified, as $K/\Q$ is. The groups $H^1(\R,E[2])$ and $H^1(\Q_3,E[2])$ vanish: $E(\R)$ is connected, so $E[2]$ is free over $\F_2[\Gal(\C/\R)]$, and $E(\Q_3)[2]=0$ as $2$ is not a cube in $\Q_3$. At $2$, the logarithm identifies $E(\Phi)\otimes\Z_2$ with $2\OO$ compatibly with $\Fr$, so $(E(\Phi)/2)^{\Fr}$ is the image of $E(\Q_2)/2$. The restriction of $b$ to $\Phi$ lies in the Kummer image of $E(\Phi)$ and is $\Fr$-invariant; as the Kummer maps are injective and $\Fr$-equivariant, and restriction from $\Q_2$ to $\Phi$ is injective on $H^1(-,E[2])$, the localisation of $b$ at $2$ lies in the Kummer image of $E(\Q_2)$. Hence $b\in\Sel_2(E/\Q)$, which is zero by $2$-descent \cite{LMFDB}.

Let $s\in\Sel_-(K_\infty,E[2^\infty])^{\Gamma_K}$ and let $s_0\in H^1(K,E[2^\infty])$ restrict to $s$. At $\mathfrak p$, the restriction of $\mathrm{loc}_\mathfrak p(s_0)$ to $\Psi_\infty$ is the localisation of $s$. It lies in the minus Kummer image and is fixed by $G^-$. Since the Kummer map is equivariant and injective, Proposition~\ref{prop:h1van} gives
\[
\mathrm{Kum}_\infty(A^-\otimes\Phi/\OO)^{G^-}
=\mathrm{Kum}_\infty\bigl((A^-\otimes\Phi/\OO)^{G^-}\bigr)
=\mathrm{Kum}_\infty\bigl(\cF(\m_\Phi)\otimes\Phi/\OO\bigr).
\]
By functoriality the last group is the restriction of the Kummer image over $\Phi$. As restriction from $\Phi$ to $\Psi_\infty$ is injective, $\mathrm{loc}_\mathfrak p(s_0)$ lies in the Kummer image of $E(\Phi)\otimes\Q_2/\Z_2$.

At a finite place $v\nmid\mathfrak p$ of $K$, the extension $K_\infty/K$ is unramified. Fix a place $w$ above $v$; then $\mathrm{loc}_w(s)=0$ by the definition of the signed Selmer group. If $v$ is not split over $\Q$, it is fixed by complex conjugation, which inverts $\Gamma_K$, so its Frobenius in the torsion-free group $\Gamma_K$ is trivial and $v$ splits completely in $K_\infty$; this covers the prime above $3$.

Otherwise $E$ has good reduction at $v$. A class killed by restriction to an unramified extension restricts trivially to inertia, so the kernel of restriction lies in
\[
H^1_{\rm ur}(K_v,E[2^\infty])=E[2^\infty]/(\mathrm{Frob}_v-1)E[2^\infty].
\]
Here $E[2^\infty]$ is unramified and $\det(1-\mathrm{Frob}_v)=\#\overline E(k_v)\ne0$, with $k_v$ the residue field. Thus $1-\mathrm{Frob}_v$ is invertible on the rational Tate module and is surjective on $E[2^\infty]$. The displayed group is zero. In both cases restriction from $K_v$ to $K_{\infty,w}$ is injective, so $\mathrm{loc}_v(s_0)=0$; the assertion at the complex place is automatic. Hence $s_0\in\Sel_{2^\infty}(E/K)=0$, and $s=0$.

Thus $\Sel_-(K_\infty,E[2^\infty])^{\Gamma_K}=0$. As $\Sel_-(K_\infty,E[2^\infty])$ is a discrete $2$-primary module, a nonzero element would span a finite $\Z_2[\Gamma_K]$-submodule, on whose $2$-torsion the finite $2$-group through which $\Gamma_K$ acts has a nonzero fixed vector; so $\Sel_-(K_\infty,E[2^\infty])=0$.
\end{proof}

\begin{corollary}\label{cor:ranks}
For every $n\ge0$, $\Sel_{2^\infty}(E/K_n)$ embeds $\OO[\Gamma_n]$-linearly into $A^+_n\otimes_\OO\Phi/\OO$. Consequently
\[
\rank E(K_n)\le\sum_{\substack{1\le k\le n\\ k\ \mathrm{odd}}}2^k=\tfrac23\bigl(4^{\lceil n/2\rceil}-1\bigr),
\]
no character of $\Gamma_n$ of exact order $2^k$ with $k$ even occurs in $E(K_n)\otimes\C$, and $\rank E(K_n)=\rank E(K_{n-1})$ for even $n\ge2$.
\end{corollary}

\begin{proof}
As $E(K_\infty)[2^\infty]=0$, restriction embeds $\Sel_-(K_n,E[2^\infty])$ into $\Sel_-(K_\infty,E[2^\infty])=0$. Hence the map from $\Sel_{2^\infty}(E/K_n)$ to $\mathrm{Kum}_n(\cF(\m_{\Psi_n})\otimes\Phi/\OO)/\mathrm{Kum}_n(A^-_n\otimes\Phi/\OO)$ is injective, and by Corollary~\ref{cor:decomp} the target is $A^+_n\otimes\Phi/\OO$. The map is $\OO$-linear for the complex multiplication and $\Gamma_n$-equivariant, $\mathfrak p$ being totally ramified in $K_n/K$.

 As $A^+_n\otimes\Phi$ is the sum of the isotypic components of $\Phi[\Gamma_n]$ for the characters of exact order $2^k$ with $k$ odd, of dimension $2^{k-1}$ each, $A^+_n$ is free over $\OO$ of rank $\sum_{k\ \mathrm{odd}}2^{k-1}$, and $E(K_n)\otimes\Q_2/\Z_2\subseteq\Sel_{2^\infty}(E/K_n)$ has $\OO$-corank at most this; its $\Z_2$-corank, which is $\rank E(K_n)$, is twice the $\OO$-corank. The characters of exact order $2^k$ with $k$ even do not occur in $A^+_n\otimes\Phi$, hence not in $E(K_n)\otimes\C$, and for $n$ even the characters of $\Gamma_n$ not factoring through $\Gamma_{n-1}$ have exact order $2^n$.
\end{proof}

For $k$ odd, Proposition~\ref{prop:rn} gives $W(\phi\chi)=-1$ for the characters of exact order $2^k$, so the bound of Corollary~\ref{cor:ranks} is the rank predicted by the conjecture of Birch and Swinnerton-Dyer when the corresponding $L$-functions vanish to order one at $s=1$.

\appendix
\section*{Appendix. The ball-arithmetic enclosure}

The enclosures in the proof of Theorem~\ref{thm:index} are obtained with the following script, which uses the ball arithmetic of Arb \cite{Jo} through its Python interface at $200$ bits. The coefficients $a_n(f)$ are computed exactly from the product expansion of $f$, the tail of $z_H$ is added to the radius, and $\Omega_E$ is obtained from $g_3(\OO_K)$ as in the proof of Lemma~\ref{lem:curve}, without any period routine. The derivative uses $\wp'(z)=-\sigma(2z)/\sigma(z)^4$. All assertions compare rigorous enclosures.
\begingroup\small
\begin{verbatim}
from flint import arb, acb, ctx
ctx.prec = 200; M = 120
c = [1] + [0]*M                      # f/q = prod (1-q^3m)^2 (1-q^9m)^2
for k in [3*m for m in range(1, M//3+1)]*2 + [9*m for m in range(1, M//9+1)]*2:
    for i in range(M, k-1, -1): c[i] -= c[i-k]
a = [0] + c[:M]
I = acb(0, 1); s11 = arb(11).sqrt()
q = (2*arb.pi()*I*acb(arb(-23)/54, s11/54)).exp()
r = arb(q.abs_upper()); tail = 2*r**(M+1)/(1-r)
z = sum(acb(a[n])/n*q**n for n in range(1, M+1) if a[n])
x0, y0 = z.real, z.imag
z = acb(arb(x0.mid(), x0.rad()+tail), arb(y0.mid(), y0.rad()+tail))
tau = acb(arb(1)/2, arb(3).sqrt()/2)          # Z + Z tau = O_K
g2, g3 = tau.elliptic_invariants()
Om = (g3.real/27).root(6)
w = z/Om
xH = w.elliptic_p(tau)/Om**2
yH = (-(2*w).elliptic_sigma(tau)/w.elliptic_sigma(tau)**4/Om**3 - 1)/2
xY = acb(arb(1)/2, -s11/2); yY = acb(-1, -s11)
assert (xH-xY).abs_upper() < arb(10)**-15 and (yH-yY).abs_upper() < arb(10)**-15
assert (yH+yY+1).abs_lower() > 6 and (xH+xY).abs_upper() < 5
cc = 2*arb.pi()/arb(3267).sqrt(); B = -4/cc*(1-(-cc).exp()).log()
assert B < 83 and arb(11).sqrt()*B/(12*arb(3).sqrt()*Om) < 8
\end{verbatim}
\endgroup
The enclosures obtained are $|x(P_H)-x(Y)|<2\cdot10^{-18}$, $|y(P_H)-y(Y)|<3\cdot10^{-17}$, $B<82.33$ and $\hat h(P_H)<7.44$, where $B$ is the bound for $L'(E^{(-11)},1)$ in the proof of Theorem~\ref{thm:index}.

\end{document}